\documentclass[11pt,reqno]{amsart}

\usepackage[margin=1.0in]{geometry}
\usepackage{amsmath,amssymb,amsthm,mathtools}
\usepackage{array}
\usepackage{booktabs}
\usepackage{graphicx}
\usepackage[protrusion=true,expansion=false]{microtype}
\usepackage[font=small,labelfont=bf,skip=6pt]{caption}
\usepackage[hidelinks]{hyperref}
\hypersetup{
  pdftitle={A Computer-Assisted Existence Proof of Three-Dimensional Traveling Waves in Circular Hagen-Poiseuille Pipe Flow},
  pdfauthor={Kristoffer Selberg},
  pdfsubject={3D circular Hagen-Poiseuille pipe traveling waves, computer-assisted existence proof},
  pdfkeywords={Navier-Stokes equations, Hagen-Poiseuille pipe flow, traveling waves, computer-assisted proof, radii polynomial, Bessel-Stokes eigenbasis, rigorous numerics}
}

\ifdefined\SIADSREVIEW
  \usepackage[mathlines]{lineno}
  \linenumbers
\fi

\newtheorem{theorem}{Theorem}[section]
\newtheorem{proposition}[theorem]{Proposition}
\newtheorem{lemma}[theorem]{Lemma}

\theoremstyle{definition}

\theoremstyle{remark}
\newtheorem{remark}[theorem]{Remark}

\numberwithin{equation}{section}

\newcommand{\R}{\mathbb{R}}
\newcommand{\C}{\mathbb{C}}
\newcommand{\Z}{\mathbb{Z}}

\newcommand{\ReNum}{\mathrm{Re}}
\newcommand{\PP}{\mathbb{P}}

\newcommand{\VG}{V_{\mathcal{G}}}
\newcommand{\XG}{X_{\mathcal{G}}}
\newcommand{\norm}[1]{\|#1\|}
\newcommand{\ip}[2]{\langle #1, #2 \rangle}
\newcommand{\divop}{\nabla\cdot}

\title[Existence of 3D Hagen--Poiseuille Pipe Traveling Waves]{A Computer-Assisted Existence Proof of Three-Dimensional Traveling Waves in Circular Hagen--Poiseuille Pipe Flow}

\author{Kristoffer Selberg}
\address{Independent Researcher, San Francisco, CA, USA}
\email{kselberg@alumni.princeton.edu}
\thanks{ORCID: \href{https://orcid.org/0009-0007-7995-7655}{0009-0007-7995-7655}.}


\begin{document}

\begin{abstract}
We prove the existence of five smooth, non-laminar, strictly three-dimensional traveling-wave solutions of the incompressible Navier--Stokes equations in a unit-radius circular pipe driven by a constant axial pressure gradient with no body force. At exact axial wavenumber $\alpha = 39/16$, we validate one isolated wave at each Reynolds number $\ReNum_P \in \{2048, 2112, \allowbreak 2176, \allowbreak 2240, 2304\}$, corresponding to bulk Reynolds numbers $\ReNum_m \in [1641.6, 1899.9]$. Each solution $(u^*, c^*)$ is locally unique at fixed $\ReNum_P$ in the three-fold shift-reflect invariant subspace $\VG \times \R$ ($\mathcal{G} = \langle R_3, \mathcal{S}\rangle \cong D_3$) under an affine phase condition. Certified signed-pair harmonic lower bounds ($\norm{u^*_{(0,\pm 1)}}_V > 0.0505$ and $\norm{u^*_{(\pm 3, 0)}}_V > 0.3415$) determine exact $D_3$ isotropy in $O(2) \times S^1_z$, exclude continuous screw symmetry, and separate the solutions from the shift-and-rotate \texttt{N3} family. The proof combines pole-regular, divergence-free weighted-Jacobi polynomial approximations with an augmented radii-polynomial contraction in the Dirichlet norm, a block Collar-Identity coercivity estimate for the non-normal linearization, and continuous cylindrical Stokes complementary-energy estimates for the unresolved modes. Across all five solutions, $r^* \in [2.9525 \times 10^{-8},\, 1.5064 \times 10^{-7}]$, $|c^* - \bar{c}| \le 3.013 \times 10^{-7}$, and $\norm{u^*}_V / r^* \ge 4.18 \times 10^6$. Self-contained open-source verification code and numerical certificates accompany the paper.
\end{abstract}

\maketitle

\section{Introduction and Main Result}
\label{sec:intro}

Incompressible viscous flow through a straight circular pipe driven by a constant axial pressure gradient with no additional body force (Hagen--Poiseuille flow) has been a central benchmark of hydrodynamic stability theory since Osborne Reynolds's 1883 transition experiments \cite{Reynolds1883}. Linearized spectral computations up to $\ReNum = 10^7$ \cite{MeseguerTrefethen2003} indicate linear stability across transitional Reynolds numbers, and Chen, Wei, and Zhang \cite{ChenWeiZhang2023} rigorously proved linear stability of the laminar parabolic profile $u_{\mathrm{lam}}(r) = (1 - r^2)\hat{e}_z$ at sufficiently high Reynolds numbers. Analytical pipe-flow results also establish uniform structural stability \cite{WangXie2022} and rigidity of bounded axisymmetric stationary solutions with nonnegative axial velocity \cite{ShaWangXie2026}, showing that non-laminar states in a straight circular pipe must break axisymmetry or stationarity. Unlike two-dimensional plane Poiseuille flow (where rigorous traveling waves have been proved by local Hopf bifurcation from neutral curves in both the incompressible \cite{LiWangZhang2026} and compressible \cite{KageiNishida2019} settings), transition in circular pipe flow is subcritical: numerical studies indicate that finite-amplitude coherent traveling-wave families appear through saddle-node and secondary bifurcations rather than local bifurcation from the laminar profile \cite{FaisstEckhardt2003,WedinKerswell2004,PringleDuguetKerswell2009} (rigorous traveling-wave bifurcations have also been proved for the reduced one-dimensional Barkley pipe-flow model \cite{EngelKuehndeRijk2022}, distinct from the full Navier--Stokes system).

Two decades ago, inspired by Nagata's equilibria in plane Couette flow \cite{Nagata1990} and Waleffe's self-sustaining roll--streak mechanism \cite{Waleffe1998}, Faisst and Eckhardt \cite{FaisstEckhardt2003} and Wedin and Kerswell \cite{WedinKerswell2004} independently discovered families of finite-amplitude, three-dimensional traveling-wave solutions of the circular pipe Navier--Stokes equations bearing $m$-fold discrete rotational symmetry and shift-reflect invariance. Subsequent experimental observations \cite{Hof2004} and numerical studies \cite{Kerswell2005,PringleKerswell2007,Eckhardt2007,PringleDuguetKerswell2009} established these numerical traveling waves (often termed ``exact coherent structures'' in the fluid-mechanics literature, denoting nonlinear root-finding solutions rather than rigorously enclosed PDE solutions) as organizing landmarks of the transitional state space.

Computer-assisted proofs (CAPs) for fluid PDEs \cite{DayLessardMischaikow2007,Rump2010,vandenBergLessard2015,NakaoPlumWatanabe2019} have progressed substantially in both wall-bounded and periodic geometries. For problems with physical boundaries, rigorous proofs have established linear instability and the critical Reynolds number of the Orr--Sommerfeld problem in plane Poiseuille flow \cite{WatanabePlumNakao2009,WaltersBassom2026}, planar steady bifurcation branches under Navier boundary conditions \cite{ArioliGazzolaKoch2021}, Hopf bifurcation in the planar Navier--Stokes equations \cite{ArioliKoch2021}, stationary solutions of the three-dimensional Navier--Stokes equations with homogeneous Dirichlet data and an applied body force \cite{LiuNakaoOishi2022}, reported nontrivial three-dimensional steady states in sinusoidally forced Waleffe flow with free-slip walls \cite{Salmond2026}, and nearly self-similar blowup for the two-dimensional Boussinesq and three-dimensional Euler equations \cite{ChenHou2022}.

In spatially periodic or unbounded domains without solid walls, validated methods have proved spontaneous periodic orbits in three-dimensional Taylor--Green forced flow on $\mathbb{T}^3$ that are homogeneous in one spatial direction \cite{vandenBergBredenLessardvanVeen2021}, rigorous Fourier--Chebyshev time integration of parabolic PDEs \cite{CadiotLessard2026}, non-uniqueness of unforced three-dimensional axisymmetric swirl-free Leray solutions in $\R^3$ \cite{CadiotIonescuJiaPalasek2026}, chaotic homoclinic tangles for Kolmogorov-forced Navier--Stokes flow on $\mathbb{T}^2$ extended via steady forcings to $\mathbb{T}^d$ ($d \ge 3$) \cite{Cadiot2026}, and a three-dimensional traveling wave on the periodic three-torus $\mathbb{T}^3$ under Taylor--Green forcing at $\nu = 0.2069$ in Chapter~4 of the doctoral thesis of van der Aalst \cite{vanderAalst2026} (Chapter~5 develops a computer-assisted framework for a related Hopf bifurcation whose rigorous numerical validation remains incomplete). To our knowledge, however, no rigorous PDE existence proof for a non-laminar, strictly three-dimensional traveling wave in pressure-driven incompressible Hagen--Poiseuille flow through a straight circular pipe with stationary no-slip walls and no additional body forcing has previously been established.

Proving the existence of three-dimensional traveling waves in a circular pipe presents three main analytical obstacles beyond periodic boxes and planar channels. First, in cylindrical coordinates $(r, \theta, z)$, the divergence and Laplacian carry $1/r$ and $1/r^2$ singularities at the pipe axis $r = 0$, coupled with homogeneous no-slip conditions at $r = 1$. We enforce exact $C^\infty$ Cartesian regularity across the axis, exact incompressibility $\divop \bar{u} = 0$, and exact wall vanishing $\bar{u}|_{r=1} = 0$ algebraically using a pole-regular weighted-Jacobi polynomial basis in helical variables $u_\pm = u_r \pm i u_\theta$ and $x = 2r^2 - 1$. Second, unlike equilibria pinned by point inversion, pipe traveling waves propagate at an a priori unknown axial speed $c \in \R$ and form a one-parameter translation family $z \mapsto z + z_0$. Augmenting the linearization on $X = \VG \times \R$ by an affine phase condition therefore requires explicit bounds on the cross-coupling between velocity and wave-speed perturbations in both the quadratic Lipschitz constant $M_2$ and the operator truncation defect $\varepsilon_{\Delta L}$.

Third, and most critically, controlling the inverse of the augmented linearization at transitional Reynolds numbers is impeded by strong non-normality. The five certified waves have bulk Reynolds numbers $\ReNum_m \in [1641.6,\, 1899.9]$; for comparison, Wedin and Kerswell \cite{WedinKerswell2004} found a three-fold traveling-wave family with a minimum bulk Reynolds number near $1251$. A pointwise strain-rate estimate gives coercivity on sufficiently high Stokes modes ($R^* = \sqrt{\ReNum_P S_{\max}(U_0)} \approx 49$--$52$), but the remaining finite-dimensional operator is large and strongly non-normal. We resolve this by decomposing the cylindrical Bessel--Stokes spectrum into four shells ($R_c = 78$, $R_N = 96$, $R_{\mathrm{ext}} = 128$, and the continuous far tail $R > 128$) and constructing a block Collar-Identity symmetrizer that couples an approximate inverse on the non-normal core to the identity on the intermediate collar shell. This reduces infinite-dimensional invertibility to a $3\times 3$ comparison matrix $Q_3 \succ 0$, certified Shift-Cholesky coercivity on the collar, and continuous cylindrical Stokes complementary-energy estimates for the unresolved far tail (Sections~\ref{sec:stokes_collar}--\ref{sec:far_tail}). All quantitative bounds are enclosed rigorously on standard CPU hardware using directed-rounding arithmetic, Jeannerod--Rump interval BLAS, arbitrary-precision FLINT/Arb, and independent exact rational closure (Section~\ref{sec:open_cpu_ver}).

Let $D_1 = \{(x, y) \in \R^2 : r = \sqrt{x^2 + y^2} < 1\}$ be the unit disk and let $\Omega = D_1 \times [0, L_z)$ be the axially periodic circular pipe of exact period $L_z = 2\pi / \alpha = 32\pi / 39$, where $\alpha = 39/16 = 2.4375$ is an exact binary-dyadic rational. Endow $\Omega$ with the normalized volume measure
\[
  d\mu = \frac{1}{\pi L_z}\, r\,dr\,d\theta\,dz, \qquad \int_\Omega d\mu = 1.
\]
Let $\VG$ denote the real Hilbert space of $L_z$-periodic, divergence-free velocity perturbations $u \in H^1(\Omega)^3$ vanishing on $\partial D_1 \times [0, L_z)$ and invariant under the order-$6$ three-fold shift-reflect symmetry group $\mathcal{G} = \langle R_3, \mathcal{S}\rangle \cong D_3$ (defined in Section~\ref{sec:formulation}, where we also prove that all five certified waves are rigorously distinct from the shift-and-rotate \texttt{N3} family of \cite{PringleDuguetKerswell2009}), equipped with the Dirichlet norm $\norm{u}_V = \norm{\nabla u}_{L^2_\mu}$. Under constant-pressure-gradient (CPG) normalization with unit pipe radius, unit laminar centerline velocity $U_{\mathrm{cl}} = 1$, and dimensionless laminar profile $u_{\mathrm{lam}}(r) = (1 - r^2)\hat{e}_z$, the Reynolds number $\ReNum_P = U_{\mathrm{cl}} R / \nu$ coincides numerically with the laminar bulk-diameter Reynolds number $\ReNum_D = 2 \bar{U}_{\mathrm{lam}} R / \nu$ because $\bar{U}_{\mathrm{lam}} = \frac{1}{2} U_{\mathrm{cl}}$. In the co-moving frame $\zeta = z - ct$, a traveling wave $u_{\mathrm{tot}}(r, \theta, z - ct) = u_{\mathrm{lam}}(r) + u^*(r, \theta, \zeta)$ with total pressure $p_{\mathrm{tot}} = -\frac{4}{\ReNum_P} z + \frac{1}{\ReNum_P} p^*(r, \theta, \zeta)$ (so $p^*$ denotes the viscously scaled perturbation pressure) satisfies the steady perturbation system
\begin{equation}
\label{eq:pipe_nse_main}
  -\Delta u^* + \ReNum_P \Big(\big((u_{\mathrm{lam}} - c^*\hat{e}_z + u^*)\cdot\nabla\big)u^* + (u^*\cdot\nabla)u_{\mathrm{lam}}\Big) + \nabla p^* = 0,
  \qquad \divop u^* = 0 \text{ in } \Omega,
  \qquad u^*|_{r=1} = 0.
\end{equation}
Endow the augmented space $\XG = \VG \times \R$ with the weighted Hilbert norm $\norm{(u, c)}_{\XG} = (\norm{u}_V^2 + \gamma_c^2 c^2)^{1/2}$ with exact dyadic weight $\gamma_c = 1/2$. Our main result is the following theorem.

\begin{theorem}[Existence of Five Isolated 3D Hagen--Poiseuille Pipe Traveling Waves]
\label{thm:main}
Fix $\alpha = 39/16$ and $\mathcal{G} = \langle R_3, \mathcal{S}\rangle \cong D_3$ (order-$6$ three-fold shift-reflect symmetry), and select any one of the five prescribed constant-pressure-gradient Reynolds numbers
\[
  \ReNum_P \in \{2048,\; 2112,\; 2176,\; 2240,\; 2304\}.
\]
For that parameter let $(\bar{u}, \bar{c}) \in \XG$ be the corresponding supplied center, where $\bar{u} \in \VG$ is an explicit Cartesian-polynomial-in-$(x, y)$, trigonometric-in-$z$ velocity field parametrized by binary-dyadic weighted-Jacobi coefficients (Section~\ref{sec:formulation}), and let $\Phi_{\mathrm{pin}}(u) := \ip{u - \bar{u}}{\phi_{\mathrm{pin}}}_V$ be the affine phase condition defined by the fixed unit Stokes eigenmode $\phi_{\mathrm{pin}} \in \VG$ in harmonic $(m, k) = (3, 1)$ specified in Section~\ref{sec:formulation}. Then in the closed ball $\overline{B}_{\XG}((\bar{u}, \bar{c}), r^*)$ of radius $r^*$ listed in Table~\ref{tab:branch_summary}, there is a unique velocity--speed pair $(u^*, c^*) \in \XG = \VG \times \R$ solving the weak traveling-wave equation \eqref{eq:pipe_nse_main} and satisfying $\Phi_{\mathrm{pin}}(u^*) = 0$. Moreover, for every $\ReNum_P$ in this five-point set:
\begin{enumerate}
  \item[\textnormal{(i)}] \textbf{Classical smoothness across $r = 0$ and exact no-slip wall.} Together with an associated axially periodic perturbation pressure $p^* \in C^\infty(\overline{\Omega})$ (unique up to an additive constant), $u^* \in C^\infty(\overline{\Omega})^3$ is smooth in Cartesian coordinates across the pipe axis $r = 0$ and satisfies $u^*|_{r=1} = 0$. On the infinite pipe $\overline{D}_1 \times \R$, the total velocity
  \[
    u_{\mathrm{tot}}^*(r, \theta, z, t) = (1 - r^2)\hat{e}_z + u^*(r, \theta, z - c^* t)
  \]
  and pressure $p_{\mathrm{tot}}^*(r, \theta, z, t) = -\frac{4}{\ReNum_P} z + \frac{1}{\ReNum_P} p^*(r, \theta, z - c^* t)$ (an affine axial pressure drop plus a periodic perturbation) solve the pressure-driven incompressible Navier--Stokes equations with no body force, $\partial_t u_{\mathrm{tot}}^* + (u_{\mathrm{tot}}^*\cdot\nabla)u_{\mathrm{tot}}^* = -\nabla p_{\mathrm{tot}}^* + \ReNum_P^{-1}\Delta u_{\mathrm{tot}}^*$, $\divop u_{\mathrm{tot}}^* = 0$, classically with exact homogeneous no-slip boundary conditions $u_{\mathrm{tot}}^*|_{r=1} = 0$.
  \item[\textnormal{(ii)}] \textbf{Certified wave speed.} The propagation speed $c^*$ lies strictly inside the interval enclosure reported in Table~\ref{tab:branch_summary}, rising monotonically across the five points from $c^* \in [0.5301793,\, 0.5301800]$ at $\ReNum_P = 2048$ to $c^* \in [0.5574477,\, 0.5574479]$ at $\ReNum_P = 2304$ (unrounded mathematical half-width $|c^* - \bar{c}| \le r^*/\gamma_c \le 3.013 \times 10^{-7}$; the $7$-decimal outward-rounded printed intervals in Table~\ref{tab:branch_summary} have displayed half-width at most $3.5 \times 10^{-7}$).
  \item[\textnormal{(iii)}] \textbf{Non-laminar separation, strict three-dimensionality, exclusion of \texttt{N3}, and exact $D_3$ isotropy.} The certified perturbation satisfies $\norm{u^*}_V \ge 0.592290$ and $\norm{u^*}_V / r^* \ge 4.18 \times 10^6$ (reaching $2.02 \times 10^7$ at $\ReNum_P = 2240$), so $u_{\mathrm{tot}}^* \neq u_{\mathrm{lam}}$. The strictly non-axisymmetric ($m \ge 3$) and strictly axially varying ($k \ge 1$) $V$-norm projections satisfy $\norm{u^*_{m \ge 3}}_V / r^* \ge 2.82 \times 10^6$ and $\norm{u^*_{k \ge 1}}_V / r^* \ge 1.32 \times 10^6$ at every point; hence $u^*$ depends nontrivially on all three coordinates $(r, \theta, z)$. Furthermore, the real signed-pair harmonic $V$-norms satisfy
  \[
    \norm{u^*_{(0, \pm 1)}}_V > 0.050536 \gg r^* \qquad\text{and}\qquad \norm{u^*_{(\pm 3, 0)}}_V > 0.3415 \gg r^*
  \]
  at all five points, rigorously excluding the shift-and-rotate \texttt{N3} symmetry subspace of \cite{PringleDuguetKerswell2009}, proving exact isotropy group $\mathcal{G} = \langle R_3, \mathcal{S}\rangle \cong D_3$ inside $O(2) \times S^1_z$ (minimal axial period $L_z$ and exact three-fold rotational symmetry), and excluding continuous screw symmetry.
  \item[\textnormal{(iv)}] \textbf{Local uniqueness in the phase-fixed $\mathcal{G}$-symmetric space $\XG$.} At fixed $\ReNum_P$ and subject to the affine phase condition $\Phi_{\mathrm{pin}}(u) = 0$, let $R_+$ denote the larger root of the certified radii polynomial; across the five points, $7.6239 \times 10^{-7} \le R_+ \le 1.7389 \times 10^{-6}$. Consequently, $(u^*, c^*)$ is the unique solution of \eqref{eq:pipe_nse_main} in $\XG = \VG \times \R$ within the uniform closed ball $\overline{B}_{\XG}((\bar{u}, \bar{c}), r_{+,\mathrm{unif}})$ of common uniqueness radius $r_{+,\mathrm{unif}} = 7.0 \times 10^{-7}$, and more sharply within each per-point interior uniqueness radius $r_+ \in [7.2427 \times 10^{-7},\, 1.6518 \times 10^{-6}]$ listed in Table~\ref{tab:branch_summary}, each a four-decimal downward rounding of $0.95\,R_+$ for which $p(r_+) < 0$ is verified in exact rational arithmetic.
\end{enumerate}
\end{theorem}

\begin{figure}[p]
  \centering
  \includegraphics[width=\textwidth]{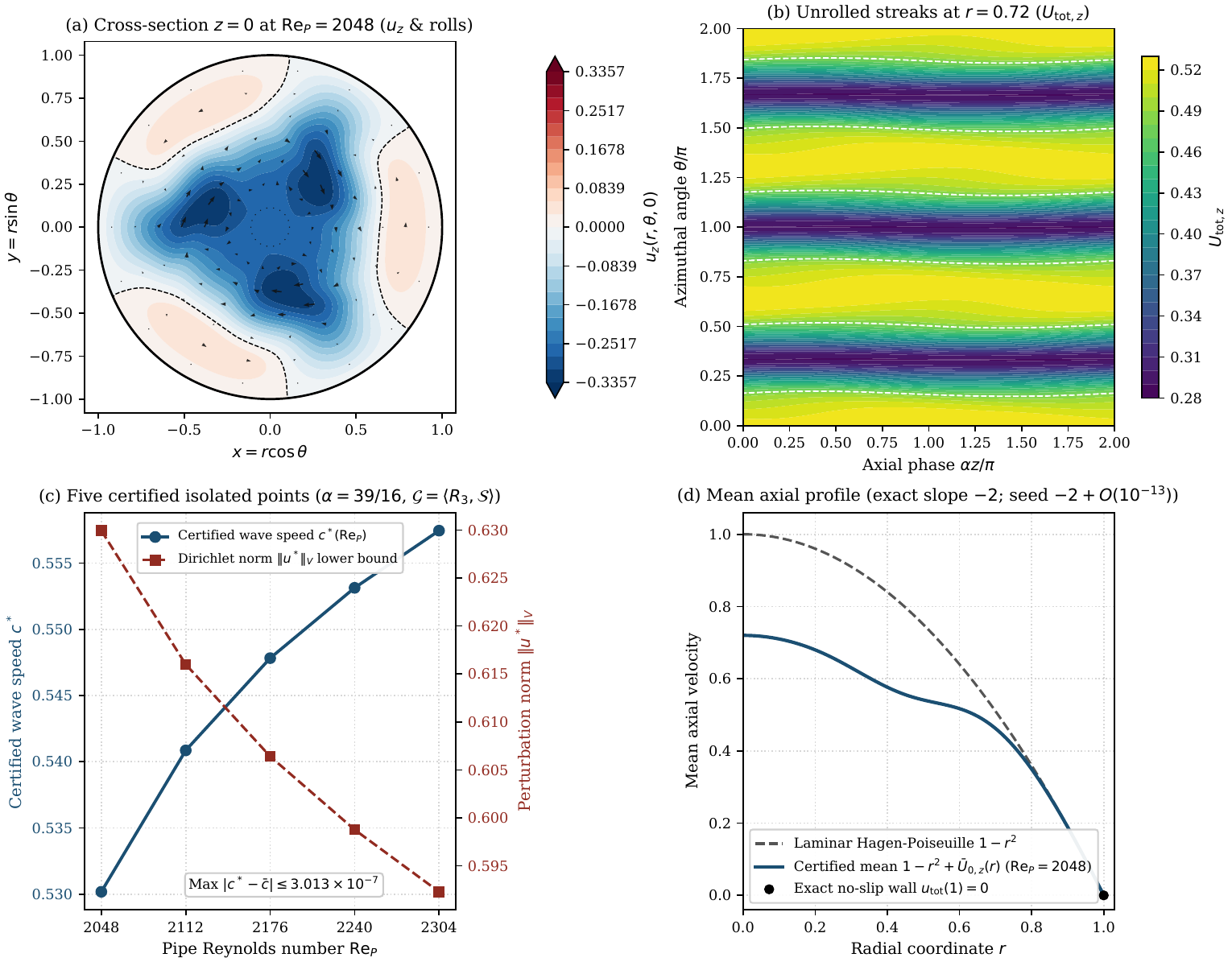}
  \caption{Visual reconstructions of the polynomial centers $\bar{u}$ for the five certified isolated three-dimensional Hagen--Poiseuille pipe traveling waves in $\VG$ ($\mathcal{G} = \langle R_3, \mathcal{S}\rangle \cong D_3$, $\alpha = 39/16$; each certified separately at fixed $\ReNum_P$ and affine phase condition $\Phi_{\mathrm{pin}}(u) = 0$; contours depict the exact weighted-Jacobi polynomial seeds $\bar{u}$, as a Dirichlet-norm ball alone does not certify pointwise contour geometry). \textbf{(a)} Pipe cross-section $z = 0$ at $\ReNum_P = 2048$: axial perturbation contours $\bar{u}_z(r,\theta,0)$ displaying three-fold high- and low-speed streaks overlaid with cross-stream roll velocity vectors $(\bar{u}_x, \bar{u}_y)$. \textbf{(b)} Unrolled cylindrical surface $r = 0.72$: total axial velocity $(1 - r^2) + \bar{u}_z$ showing wavy shift-reflect streaks. \textbf{(c)} Five isolated certified points $\ReNum_P \in \{2048, 2112, \allowbreak 2176, \allowbreak 2240, 2304\}$ (connecting segments are visual guides only): certified wave speed $c^*(\ReNum_P)$ and perturbation Dirichlet norm lower bound $\norm{u^*}_V$. \textbf{(d)} Mean axial velocity profile $1 - r^2 + \bar{U}_{0,z}(r)$ at $\ReNum_P = 2048$ compared with laminar Hagen--Poiseuille flow $1 - r^2$, illustrating centerline blunting, bulk throughput reduction, and exact no-slip wall pinning; under prescribed constant axial pressure gradient $-4/\ReNum_P$, the exact solution's mean axial wall derivative is identically $-2$ (the polynomial center differs from this slope by less than $1.2 \times 10^{-13}$).}
  \label{fig:hero}
\end{figure}

\begin{remark}[Scope boundaries and bulk-flow observables]
\label{rem:scope_bulk}
Theorem~\ref{thm:main} certifies existence and local uniqueness independently at each of the five Reynolds numbers $\ReNum_P \in \{2048, 2112, \allowbreak 2176, \allowbreak 2240, 2304\}$ at fixed $\alpha = 39/16$ and affine phase condition $\Phi_{\mathrm{pin}}(u) = 0$. It does not construct a validated continuation curve connecting these points, enclose a saddle-node turning point, prove spectral stability, or rigorously identify the solutions with a specific named numerical branch (such as \texttt{S3} or \texttt{N3}) beyond establishing exact isotropy $\mathcal{G} = \langle R_3, \mathcal{S}\rangle \cong D_3$ and excluding \texttt{N3}.

To enclose the bulk-velocity Reynolds number $\ReNum_m := 2 U_{\mathrm{bulk}}(u^*)\,\ReNum_P$, where $U_{\mathrm{bulk}}(u) := \frac{1}{2} + \ell(u)$ and $\ell(v) := \int_\Omega v_z\,d\mu = \int_0^1 2r\,\hat{v}_{z,0,0}(r)\,dr$, observe that the Dirichlet Riesz representer of $\ell$ on $V$ is $\frac{1}{4}(1 - r^2)\hat{e}_z$, since $-\Delta\big(\frac{1}{4}(1 - r^2)\hat{e}_z\big) = \hat{e}_z$ with vanishing wall value. Hence $\norm{\ell}_{V^*} = \norm{\frac{1}{4}(1 - r^2)\hat{e}_z}_V = 1/\sqrt{8}$, yielding the exact error propagation $|U_{\mathrm{bulk}}(u^*) - U_{\mathrm{bulk}}(\bar{u})| \le r^*/\sqrt{8}$, while $U_{\mathrm{bulk}}(\bar{u})$ is integrated exactly from $\bar{u}$ by $176$-node Gauss--Legendre quadrature in $\ge 266$-bit Arb. Moreover, testing the total traveling-wave equation against $u_{\mathrm{tot}}^* = u_{\mathrm{lam}} + u^*$ yields the exact steady energy balance $\norm{u^*}_V^2 = 2 - 4 U_{\mathrm{bulk}}(u^*)$; the independently computed enclosures of the two sides overlap at each of the five parameter values. The five waves span $\ReNum_m \in [1641.64,\, 1899.87]$ with normalized wave speed $c^*/U_{\mathrm{bulk}} \in [1.3228,\, 1.3521]$, and Darcy friction factor $f_D = 16/(\ReNum_P U_{\mathrm{bulk}}^2)$ (rounded point estimates from certified intervals) decreasing from $0.04864$ (versus laminar $64/\ReNum_m = 0.03899$) at $\ReNum_P = 2048$ to $0.04085$ (versus laminar $0.03369$) at $\ReNum_P = 2304$ (Table~\ref{tab:branch_summary}). Figure~\ref{fig:hero} displays the roll--streak structure of the polynomial center $\bar{u}$ at $\ReNum_P = 2048$ together with the five certified wave speeds and mean velocity profile.
\end{remark}

The paper is organized as follows. Section~\ref{sec:formulation} sets up the cylindrical weak formulation, symmetry group $\mathcal{G}$, phase condition, and pole-regular polynomial basis. Section~\ref{sec:radii_and_apriori} proves the augmented radii-polynomial theorem and a priori cylindrical bounds ($C_4^2$, $\varepsilon_{\Delta L}$, and $S_{\max}(U_0)$). Section~\ref{sec:stokes_collar} develops the four-shell cylindrical Bessel--Stokes eigenbasis, catalog completeness, Collar-Identity coercivity, and quadrature error analysis. Section~\ref{sec:far_tail} establishes the continuous complementary-energy bounds for the far tail and all-orbit residual. Section~\ref{sec:open_cpu_ver} details the floating-point arithmetic contract and verification workflow, and Section~\ref{sec:results} completes the proof of Theorem~\ref{thm:main} and presents the quantitative certificates.

\clearpage

\section{Cylindrical Formulation, Symmetry Group \texorpdfstring{$\mathcal{G} = \langle R_3, \mathcal{S}\rangle$}{G=<R3,S>}, and Pole-Regular Basis}
\label{sec:formulation}

\subsection{Hilbert spaces, helical variables, and weak traveling-wave operator}
On $\Omega = D_1 \times [0, L_z)$ with $L_z = 2\pi / \alpha$ ($\alpha = 39/16$) and normalized volume measure $d\mu = (\pi L_z)^{-1} r\,dr\,d\theta\,dz$, any scalar field $f(r, \theta, z) = \sum_{(m, k) \in \Z^2} \hat{f}_{m, k}(r) e^{i(m\theta + \alpha k z)}$ obeys Parseval's identity
\begin{equation}
\label{eq:cyl_parseval}
  \norm{f}_{L^2_\mu}^2 = \int_\Omega |f|^2\,d\mu = \sum_{(m, k) \in \Z^2} 2 \int_0^1 |\hat{f}_{m, k}(r)|^2\,r\,dr.
\end{equation}
To diagonalize the vector Laplacian in cylindrical coordinates, we work in the complex helical velocity components
\[
  u_+ := u_r + i u_\theta, \qquad u_- := u_r - i u_\theta, \qquad u_z,
\]
for which $|u|^2 = u_r^2 + u_\theta^2 + u_z^2 = \frac{1}{2}(|u_+|^2 + |u_-|^2) + |u_z|^2$. On each Fourier harmonic $e^{i(m\theta + \alpha k z)}$ with $\kappa := \alpha k$, the divergence, pressure gradient, and vector Laplacian act componentwise without coupling $u_+$, $u_-$, and $u_z$ in the Laplacian:
\begin{align}
  (\divop u)_{m, k} &= \tfrac{1}{2}\Big(\partial_r + \frac{m+1}{r}\Big)\hat{u}_{+, m, k} + \tfrac{1}{2}\Big(\partial_r - \frac{m-1}{r}\Big)\hat{u}_{-, m, k} + i\kappa\,\hat{u}_{z, m, k}, \label{eq:helical_div} \\
  (\nabla q)_{m, k} &= \Big(\big(\partial_r - \frac{m}{r}\big)\hat{q}_{m, k},\; \big(\partial_r + \frac{m}{r}\big)\hat{q}_{m, k},\; i\kappa\,\hat{q}_{m, k}\Big) \quad \text{in } (+, -, z), \label{eq:helical_grad} \\
  (\Delta u)_{m, k} &= \big(\mathcal{L}_{m+1} \hat{u}_{+, m, k},\; \mathcal{L}_{m-1} \hat{u}_{-, m, k},\; \mathcal{L}_m \hat{u}_{z, m, k}\big), \label{eq:helical_lap}
\end{align}
where $\mathcal{L}_\nu := \partial_{rr} + \frac{1}{r}\partial_r - \frac{\nu^2}{r^2} - \kappa^2$ is the scalar Bessel--Helmholtz operator of order $\nu$. Notice that for a real vector field $u = (u_r, u_\theta, u_z)^T$, complex conjugation swaps the helical components:
\begin{equation}
\label{eq:helical_reality}
  \hat{u}_{+, -m, -k}(r) = \overline{\hat{u}_{-, m, k}(r)}, \qquad
  \hat{u}_{-, -m, -k}(r) = \overline{\hat{u}_{+, m, k}(r)}, \qquad
  \hat{u}_{z, -m, -k}(r) = \overline{\hat{u}_{z, m, k}(r)}.
\end{equation}

Define the standard solenoidal spaces \cite{Temam2001,Galdi2011}
\begin{align*}
  H &= \overline{\{u \in C^\infty_{\mathrm{per}}(\overline{\Omega})^3 : \divop u = 0,\ u|_{r=1} = 0\}}^{\,L^2_\mu}, \\
  V &= \{u \in H^1_{\mathrm{per}}(\Omega)^3 : \divop u = 0,\ u|_{r=1} = 0\},
\end{align*}
endowed with the Dirichlet inner product $\ip{u}{v}_V = \int_\Omega \nabla u : \nabla v\,d\mu$ and norm $\norm{u}_V = \norm{\nabla u}_{L^2_\mu}$. Because every Cartesian component of $u \in V$ belongs to $H_0^1(D_1)$ on each axial slice $z$, the sharp Dirichlet Poincar\'e inequality on the unit disk yields
\begin{equation}
\label{eq:disk_poincare}
  \norm{u}_{L^2_\mu} \le \frac{1}{j_{0,1}}\norm{\nabla_{xy} u}_{L^2_\mu} \le \frac{1}{j_{0,1}}\norm{u}_V \qquad \forall u \in V,
\end{equation}
where $j_{0,1} \approx 2.4048255577$ is the first positive zero of the Bessel function $J_0$. Let $S : V \to V^*$ be the Riesz isomorphism (weak cylindrical Stokes operator) defined by $\ip{Su}{\varphi}_{V^*,V} = \ip{u}{\varphi}_V$, so $\norm{S}_{V\to V^*} = \norm{S^{-1}}_{V^*\to V} = 1$.

Writing $u_{\mathrm{lam}}(r) = (1 - r^2)\hat{e}_z$, the weak traveling-wave perturbation operator $F : V \times \R \to V^*$ is defined by
\begin{equation}
\label{eq:pipe_F_def}
  \ip{F(u, c)}{\varphi}_{V^*,V} = \ip{\nabla u}{\nabla \varphi}_{L^2_\mu}
  + \ReNum_P \int_\Omega \Big(\big((u_{\mathrm{lam}} - c\hat{e}_z + u)\cdot\nabla\big)u + (u\cdot\nabla)u_{\mathrm{lam}}\Big)\cdot\varphi\,d\mu
\end{equation}
for all $\varphi \in V$. Since $\divop u_{\mathrm{lam}} = 0$ and $(u_{\mathrm{lam}} - c\hat{e}_z)\cdot \hat{e}_r|_{r=1} = 0$, $F$ is $C^\infty$ and quadratic in $(u, c)$, with Fr\'echet derivative
\begin{equation}
\label{eq:pipe_DF_def}
  DF(u, c)[h, \delta c] = S h + B(u_{\mathrm{lam}} - c\hat{e}_z + u)h - \ReNum_P\,\delta c\,\PP(\partial_z u),
\end{equation}
where $\ip{B(U)h}{\varphi}_{V^*,V} := \ReNum_P \int_\Omega \big((U\cdot\nabla)h + (h\cdot\nabla)U\big)\cdot\varphi\,d\mu$ and $\ip{\PP(\partial_z u)}{\varphi}_{V^*,V} := \int_\Omega (\partial_z u)\cdot\varphi\,d\mu$.

\subsection{Three-fold shift-reflect symmetry \texorpdfstring{$\mathcal{G} = \langle R_3, \mathcal{S}\rangle$}{G=<R3,S>} and exact zero-residual phase pinning}
Following the three-fold shift-reflect symmetry framework of Faisst and Eckhardt \cite{FaisstEckhardt2003} and Wedin and Kerswell \cite{WedinKerswell2004}, let $\mathcal{G} = \langle R_3, \mathcal{S}\rangle \cong D_3$ be the non-abelian dihedral symmetry group of order six (since $\mathcal{S}$ reverses $\theta$, yielding $\mathcal{S} R_3 \mathcal{S}^{-1} = R_3^{-1}$) generated by azimuthal $2\pi/3$-rotation $R_3$ and axial half-period shift-reflect $\mathcal{S}$:
\begin{align}
  (R_3 u)(r, \theta, z) &= \big(u_r(r, \theta + \tfrac{2\pi}{3}, z),\; u_\theta(r, \theta + \tfrac{2\pi}{3}, z),\; u_z(r, \theta + \tfrac{2\pi}{3}, z)\big), \label{eq:sym_R3} \\
  (\mathcal{S} u)(r, \theta, z) &= \big(u_r(r, -\theta, z + \tfrac{L_z}{2}),\; -u_\theta(r, -\theta, z + \tfrac{L_z}{2}),\; u_z(r, -\theta, z + \tfrac{L_z}{2})\big). \label{eq:sym_S_pipe}
\end{align}
Let $\VG = \{u \in V : g u = u \;\forall g \in \mathcal{G}\}$ and $\XG = \VG \times \R$. For any unsigned canonical harmonic $(m, k)$, we denote by $u_{(0, \pm 1)}$ (resp.\ $u_{(\pm 3, 0)}$) the orthogonal projection of $u$ onto the real signed-pair subspace $\{(0, 1), (0, -1)\}$ (resp.\ $\{(3, 0), (-3, 0)\}$), whose squared Dirichlet norm is $2\int_0^1 2r\,|\nabla \hat{u}_{m,k}|^2\,dr$ (differing by a factor of $\sqrt{2}$ in norm from a single complex Fourier coefficient).

Notice that $\mathcal{G} = \langle R_3, \mathcal{S}\rangle$ is strictly less restrictive than the \texttt{N3} symmetry class of Pringle, Duguet, and Kerswell \cite{PringleDuguetKerswell2009}, which additionally imposes shift-and-rotate invariance $(\Omega_3 u)(r, \theta, z) = u(r, \theta + \pi/3, z + L_z/2)$. Since $\Omega_3$ multiplies harmonic $(m, k)$ by $(-1)^{m/3 + k}$, every field in \texttt{N3} has $u_{(0, \pm 1)} \equiv 0$. By contrast, all five solutions in Theorem~\ref{thm:main} satisfy $\norm{u^*_{(0,\pm 1)}}_V > 0.050536 \gg r^*$ and $\norm{u^*_{(\pm 3, 0)}}_V > 0.3415 \gg r^*$. The first bound excludes \texttt{N3} and forces any rotation--translation symmetry $(\theta, z) \mapsto (\theta + \phi, z + \Delta z)$ of $u^*$ to obey $\alpha \Delta z \in 2\pi\Z$ (minimal axial period $L_z$). The second then forces $3\phi \in 2\pi\Z$, establishing exact three-fold rotational symmetry and excluding continuous screw symmetry. Composing any reflection--translation symmetry with $\mathcal{S}$ reduces it to a rotation--translation, so the exact isotropy group of $u^*$ in $O(2) \times S^1_z$ is $\mathcal{G} \cong D_3$.

\begin{lemma}[$\mathcal{G}$-Equivariance, Canonical Orbits, and Smoothness Across $r = 0$]
\label{lem:pipe_symmetry}
The following statements hold:
\begin{enumerate}
  \item[\textnormal{(a)}] Every $g \in \mathcal{G}$ is a unitary operator on $H$ and $V$ fixing $u_{\mathrm{lam}}$ and $\hat{e}_z$, and $F(gu, c) = g F(u, c)$ for all $(u, c) \in V \times \R$. Hence $F$ maps $\XG$ into $\VG^*$, and any zero $(u^*, c^*) \in \XG$ of $F|_{\XG}$ satisfies $F(u^*, c^*) = 0$ in the full space $V^*$.
  \item[\textnormal{(b)}] A real field $u \in V$ lies in $\VG$ if and only if $\hat{u}_{m, k} \equiv 0$ whenever $m \not\equiv 0 \pmod 3$, and for every $(m, k) \in 3\Z \times \Z$ with shift-reflect sign $s_{\mathrm{ref}} := (-1)^k$,
  \begin{equation}
  \label{eq:pipe_sym_fourier}
    \hat{u}_{+, -m, k}(r) = s_{\mathrm{ref}}\,\hat{u}_{-, m, k}(r), \qquad
    \hat{u}_{-, -m, k}(r) = s_{\mathrm{ref}}\,\hat{u}_{+, m, k}(r), \qquad
    \hat{u}_{z, -m, k}(r) = s_{\mathrm{ref}}\,\hat{u}_{z, m, k}(r).
  \end{equation}
  Combining \eqref{eq:helical_reality} and \eqref{eq:pipe_sym_fourier}, every $u \in \VG$ is uniquely determined by its canonical unsigned harmonics $(m, k) \in 3\Z_{\ge 0} \times \Z_{\ge 0}$, with orbit multiplicity $M_{\mathrm{orb}}(m, k) = 1$ for $(0, 0)$, $2$ when exactly one of $m, k$ vanishes, and $4$ when $m > 0$ and $k > 0$. Moreover, $\mathcal{S}$ pins azimuthal rotation (eliminating the $S^1_\theta$ rotation kernel), leaving only the one-dimensional axial translation symmetry $z \mapsto z + z_0$.
  \item[\textnormal{(c)}] Every weak solution $(u^*, c^*) \in \XG$ of $F(u^*, c^*) = 0$ belongs to $C^\infty(\overline{\Omega})^3$ in Cartesian coordinates (including across the coordinate axis $r = 0$) with an associated pressure $p^* \in C^\infty(\overline{\Omega})$, solving \eqref{eq:pipe_nse_main} classically.
\end{enumerate}
\end{lemma}

\begin{proof}
Direct substitution into \eqref{eq:pipe_F_def} confirms that $R_3$ and $\mathcal{S}$ preserve $\divop u = 0$, $u|_{r=1} = 0$, $u_{\mathrm{lam}}$, $\hat{e}_z$, and $\ip{\cdot}{\cdot}_V$. By averaging over the finite group $\mathcal{G}$ ($|\mathcal{G}| = 6$), $F(u, c)$ annihilates $\VG^\perp$ whenever $u \in \VG$, proving (a). Part~(b) follows directly by applying the Fourier transform to \eqref{eq:sym_R3}--\eqref{eq:sym_S_pipe} and observing that in Cartesian coordinates on the smooth cylinder $\Omega = D_1 \times [0, L_z)$ the axis $r = 0$ is an interior line with no boundary; standard elliptic bootstrap regularity for the steady 3D Navier--Stokes system on smooth domains with smooth Dirichlet boundary data \cite[Chapter~IX]{Galdi2011}, \cite[Chapter~II]{Temam2001} yields $u^* \in C^\infty(\overline{\Omega})^3$ and $p^* \in C^\infty(\overline{\Omega})$, proving (c).
\end{proof}

To eliminate the remaining one-dimensional axial translation symmetry without introducing any floating-point pinning residual, we fix the unit-norm core Stokes eigenmode $\phi_{\mathrm{pin}} \in \VG$ at zero-based core row $1238$ (canonical catalog index $16$, harmonic $(m, k) = (3, 1)$, phase $1$, chosen heuristically for large $|\ip{\partial_z u_0}{\phi_{\mathrm{pin}}}_{L^2_\mu}|$; exact maximization is neither claimed nor needed), let $\mathcal{Y}_{\mathcal{G}} := \VG^* \times \R$ with Hilbert norm $\norm{(f, \eta)}_{\mathcal{Y}_{\mathcal{G}}} := (\norm{f}_{\VG^*}^2 + \eta^2)^{1/2}$, and define the augmented operator $\mathcal{F} : \XG \to \mathcal{Y}_{\mathcal{G}}$ by
\begin{equation}
\label{eq:augmented_F}
  \mathcal{F}(u, c) := \Big(F(u, c),\; \Phi_{\mathrm{pin}}(u)\Big), \qquad
  \Phi_{\mathrm{pin}}(u) := \ip{u - \bar{u}}{\phi_{\mathrm{pin}}}_V.
\end{equation}
Because $\Phi_{\mathrm{pin}}$ is affine in $u$ and centered at $\bar{u}$, it satisfies three exact identities: (i) the scalar pin residual $\Phi_{\mathrm{pin}}(\bar{u}) = 0$ vanishes identically, (ii) its derivative $D\Phi_{\mathrm{pin}}[h, \delta c] = \ip{h}{\phi_{\mathrm{pin}}}_V$ is a single unit row in the Stokes eigenbasis, and (iii) $D^2\Phi_{\mathrm{pin}} \equiv 0$ (zero contribution to $M_2$ or $\varepsilon_{\Delta L}$). Moreover, at the certified fixed point $w^* = (u^*, c^*)$, strict contraction of $T$ implies invertibility of $D\mathcal{F}(w^*)$; since the smooth axial-translation tangent $(\partial_z u^*, 0) \in \XG$ is nonzero (by $\norm{u^*_{(0,\pm 1)}}_V > 0$) and lies in $\ker DF(u^*, c^*)$, necessarily $\ip{\partial_z u^*}{\phi_{\mathrm{pin}}}_V \neq 0$, proving local transversality of the phase section in $\VG$.

\subsection{Exact \texorpdfstring{$r = 0$}{r=0} pole-regular, divergence-free weighted-Jacobi polynomial basis}
A smooth Cartesian vector field on $D_1$ satisfies exact parity and pole-order conditions at $r = 0$ \cite{MeseguerTrefethen2003}: for each unsigned $(m \ge 0, k \ge 0)$, its helical Fourier amplitudes have the exact analytic form
\begin{equation}
\label{eq:pole_structure}
  \hat{u}_{+, m, k}(r) = r^{m+1} A_+(r^2), \qquad
  \hat{u}_{-, m, k}(r) = r^{|m-1|} A_-(r^2), \qquad
  \hat{u}_{z, m, k}(r) = r^m A_z(r^2),
\end{equation}
where $A_+, A_-, A_z$ are smooth functions of $r^2 = \frac{1 + x}{2}$ ($x \in [-1, 1]$). For our stored finite-dimensional trial fields $\bar{u}$ and $u_0$, we take $A_+, A_-, A_z$ to be finite polynomials expanded in the weighted Jacobi polynomials $P_j^{(0, b)}(x)$ with $b = \max(0, m - 1)$ (normalized by $P_j^{(0, b)}(1) = 1$ and orthogonal with respect to the radial weight $r^{2b+1}\,dr$ under $x = 2r^2 - 1$), enforcing $u|_{r=1} = 0$ and $\divop u = 0$ \emph{identically} with zero $1/r$ division across all four $(m, k)$ symmetry classes:
\begin{itemize}
  \item \emph{Case $(m = 0, k = 0)$:} $\hat{u}_\pm = 0$, $\hat{u}_z = (1 - r^2) P_j^{(0, 0)}(x)$ (mean axial perturbation; $\mathcal{S}$ forces zero mean swirl).
  \item \emph{Case $(m > 0, k = 0)$:} (a) axial streak $\hat{u}_z = r^m (1 - r^2) P_j^{(0, m-1)}(x)$, $\hat{u}_\pm = 0$; (b) in-plane roll generated by streamfunction $\psi = r^m (1 - r^2)^2 P_j^{(0, m-1)}(x) =: r^m \Psi(r^2)$, giving $\hat{u}_+ = -2 r^{m+1} \Psi'(r^2)$ and $\hat{u}_- = 2 r^{m-1}(m \Psi(r^2) + r^2 \Psi'(r^2))$.
  \item \emph{Case $(m = 0, k > 0)$:} when $k$ is odd ($s_{\mathrm{ref}} = -1$), pure swirl $\hat{u}_+ = -\hat{u}_- = i r (1 - r^2) P_j^{(0, 0)}(x)$, $\hat{u}_z = 0$; when $k$ is even ($s_{\mathrm{ref}} = +1$), pure meridional $\hat{u}_+ = \hat{u}_- = r (1 - r^2)^2 P_j^{(0, 0)}(x) =: r \Psi(r^2)$, $\hat{u}_z = \frac{2i}{\kappa}(\Psi(r^2) + r^2 \Psi'(r^2))$.
  \item \emph{Case $(m > 0, k > 0)$:} setting $A_\pm(r^2) = (1 - r^2) Q_\pm(r^2)$ with pairs $(Q_+, Q_-) \in \{(1, -1)\} \cup \{(P_j^{(0,m-1)} - 1, 0),\, (0, P_j^{(0,m-1)} - 1)\}_{j \ge 1}$ (so $A_+(1) = A_-(1) = 0$ and $A_+'(1) + A_-'(1) = 0$), and recovering $\hat{u}_z$ algebraically from \eqref{eq:helical_div} as
  \begin{equation}
  \label{eq:uz_algebraic}
    \hat{u}_z(r) = \frac{i}{\kappa}\, r^m \Big((m+1) A_+(r^2) + r^2 A_+'(r^2) + A_-'(r^2)\Big).
  \end{equation}
\end{itemize}

\begin{lemma}[Exact $\VG$ Membership and Pole Regularity of $\bar{u}$ and $u_0$]
\label{lem:exact_poly_vg}
For every finite collection of binary-dyadic coefficients in the basis above, the resulting velocity field $u$ belongs to $\VG \cap C^\infty(\overline{\Omega})^3$ identically: $u|_{r=1} = 0$, $\divop u = 0$, $u$ is a smooth Cartesian polynomial across $r = 0$, and $g u = u$ for all $g \in \mathcal{G}$. In particular, $U_0 := u_{\mathrm{lam}} - \bar{c}\hat{e}_z + u_0$ satisfies $\divop U_0 = 0$ and $(U_0)_r|_{r=1} = 0$ identically, whence
\begin{equation}
\label{eq:pipe_ibp_zero}
  \int_\Omega \big((U_0\cdot\nabla)v\big)\cdot v\,d\mu = 0 \qquad \forall v \in V.
\end{equation}
\end{lemma}

\begin{proof}
Because every basis function has the form \eqref{eq:pole_structure} with polynomials in $r^2$, transforming back to Cartesian components $(u_x, u_y, u_z)$ yields finite polynomials in $(x, y)$ multiplied by $e^{i\alpha k z}$, hence $C^\infty(\overline{\Omega})^3$ across $r = 0$. At $r = 1$, every $A_\pm$ carries a factor $(1 - r^2)$, and in the $(m > 0, k > 0)$ case $A_+(1) = A_-(1) = 0$ together with $Q_+(1) + Q_-(1) = 0$ yields $A_+'(1) + A_-'(1) = -(Q_+(1) + Q_-(1)) = 0$, so $\hat{u}_z(1) = 0$ by \eqref{eq:uz_algebraic}. Direct substitution into \eqref{eq:helical_div} using $\big(\partial_r + \frac{m+1}{r}\big)(r^{m+1} A_+(r^2)) = 2 r^m((m+1)A_+ + r^2 A_+')$ and $\big(\partial_r - \frac{m-1}{r}\big)(r^{m-1} A_-(r^2)) = 2 r^m A_-'$ cancels all $1/r$ terms algebraically and gives $(\divop u)_{m,k} \equiv 0$. Finally, $\mathcal{G}$-invariance holds by construction: every stored canonical harmonic $(m, k) \in 3\Z_{\ge 0} \times \Z_{\ge 0}$ is completed to its real orbit through \eqref{eq:helical_reality} and \eqref{eq:pipe_sym_fourier} (with $s_{\mathrm{ref}} = (-1)^k$ enforced on the $m = 0$ families above), so $g u = u$ for all $g \in \mathcal{G}$ by Lemma~\ref{lem:pipe_symmetry}(b). Integration by parts on $\Omega$ with $\divop U_0 = 0$ and $(U_0)_r|_{r=1} = 0$ proves \eqref{eq:pipe_ibp_zero}.
\end{proof}

\begin{remark}[Diagnostic basis evaluation and data-file naming]
\label{rem:basis_diag}
While admissibility rests solely on the algebraic identities of Lemma~\ref{lem:exact_poly_vg}, independent $\ge 266$-bit FLINT/Arb evaluations across interior radii on all $596$ canonical orbits of $\bar{u}$ and $579$ of $u_0$ confirm wall vanishing and divergence residuals below $10^{-50}$ (Table~\ref{tab:arb_verification}). In the accompanying archive, the velocity-center files retain the legacy prefix \texttt{n3\_Re*\_exact\_poly.npz} and historical metadata fields that are ignored by the verifier; the certified symmetry group is strictly $\mathcal{G} = \langle R_3, \mathcal{S}\rangle \cong D_3$ with \texttt{N3} excluded.
\end{remark}

For each Reynolds number $\ReNum_P \in \{2048, 2112, \allowbreak 2176, \allowbreak 2240, 2304\}$, $\bar{u}$ has $596$ canonical $(m, k)$ orbits (at most $164$ radial basis functions per orbit, exact radial polynomial degree in $r$ at most $171$ of the pole-regular form $r^\nu A(r^2)$), while $u_0 \in \VG$ is an exact lower-degree projection ($579$ orbits, exact radial polynomial degree $\le 133$) chosen so that all base-field Chebyshev coefficients vanish identically above degree $133$ while keeping $\norm{\bar{u} - u_0}_V \sim 10^{-8}$.

\section{Radii-Polynomial Contraction and A Priori Cylindrical Bounds}
\label{sec:radii_and_apriori}

Let $L^{(0)} : \XG \to \mathcal{Y}_{\mathcal{G}}$ denote the linearized augmented operator around $(u_0, \bar{c})$, namely
\begin{equation}
\label{eq:L0_def}
  L^{(0)}[h, \delta c] := \Big(S h + B(U_0)h - \ReNum_P\,\delta c\,\PP(\partial_z u_0),\; \ip{h}{\phi_{\mathrm{pin}}}_V\Big),
  \qquad U_0 := u_{\mathrm{lam}} - \bar{c}\hat{e}_z + u_0.
\end{equation}
Let $J_{\XG} : \XG \to \mathcal{Y}_{\mathcal{G}}$ be the isometric isomorphism $J_{\XG}(h, \delta c) := (S h, \gamma_c \delta c)$. In the $\XG$-orthonormal basis $\{(\Phi_j, 0)\}_{j \ge 1} \cup \{(0, \gamma_c^{-1})\}$ and $\mathcal{Y}_{\mathcal{G}}$-orthonormal basis $\{(S\Phi_j, 0)\}_{j \ge 1} \cup \{(0, 1)\}$, the operator $L := J_{\XG}^{-1} L^{(0)} : \XG \to \XG$ has pin row $\ip{h}{\phi_{\mathrm{pin}}}_V$ (a single unit entry), wave-speed column $(-\ReNum_P / \gamma_c)\PP(\partial_z u_0)$, and zero bottom-right entry. Once $L^{(0)}$ is proved to be a boundedly invertible isomorphism with $\norm{(L^{(0)})^{-1}}_{\mathcal{Y}_{\mathcal{G}}\to\XG} = \norm{L^{-1}}_{\XG\to\XG} \le K_0$, define the Newton-like fixed-point operator $T : \XG \to \XG$ by
\[
  T(w) := w - (L^{(0)})^{-1} \mathcal{F}(w), \qquad w = (u, c) \in \XG.
\]

\begin{theorem}[Augmented Traveling-Wave Radii-Polynomial Theorem]
\label{thm:radii}
Suppose $L^{(0)} : \XG \to \mathcal{Y}_{\mathcal{G}}$ is boundedly invertible with $\norm{(L^{(0)})^{-1}}_{\mathcal{Y}_{\mathcal{G}}\to\XG} \le K_0$, and suppose nonnegative constants $Y_0, Z_1, Z_2$ satisfy
\begin{align}
  \norm{T(\bar{w}) - \bar{w}}_{\XG} &\le K_0 \norm{F(\bar{u}, \bar{c})}_{V^*} \le Y_0, \label{eq:Y0_pipe} \\
  \norm{I - (L^{(0)})^{-1} D\mathcal{F}(\bar{w})}_{\XG\to\XG} &\le K_0 \norm{D\mathcal{F}(\bar{w}) - L^{(0)}}_{\XG\to\mathcal{Y}_{\mathcal{G}}} \le K_0 \varepsilon_{\Delta L} \le Z_1, \label{eq:Z1_pipe} \\
  \sup_{w \in \overline{B}_{\XG}(\bar{w}, r)} \norm{(L^{(0)})^{-1}\big(D\mathcal{F}(w) - D\mathcal{F}(\bar{w})\big)}_{\XG\to\XG} &\le Z_2 r \qquad \forall r > 0, \label{eq:Z2_pipe}
\end{align}
with $Z_2 = K_0 M_2$, where
\begin{equation}
\label{eq:M2_formula}
  M_2 := \ReNum_P C_4^2 \left(1 + \sqrt{1 + \kappa_c^2}\right), \qquad \kappa_c := \frac{1}{\gamma_c C_4^2 j_{0,1}},
\end{equation}
and $C_4 > 0$ satisfies $\norm{u}_{L^4_\mu}^2 \le C_4^2 \norm{u}_V^2$ for all $u \in V$. Define the sharp quadratic radii polynomial
\begin{equation}
\label{eq:radii_poly_pipe}
  p(r) := \frac{1}{2} Z_2 r^2 - (1 - Z_1)r + Y_0.
\end{equation}
If there exists $r^* > 0$ such that $p(r^*) < 0$ and $Z_1 + Z_2 r^* < 1$, then $T$ maps $\overline{B}_{\XG}(\bar{w}, r^*)$ into itself as a strict contraction with constant at most $Z_1 + Z_2 r^* < 1$, and there exists a unique $w^* = (u^*, c^*) \in \overline{B}_{\XG}(\bar{w}, r^*)$ satisfying $\mathcal{F}(w^*) = 0$. Furthermore, whenever $Z_1 < 1$ and $\Delta := (1 - Z_1)^2 - 2 Y_0 Z_2 > 0$ with roots $r_\pm^{\mathrm{root}} = \big((1 - Z_1) \pm \sqrt{\Delta}\big)/Z_2$, the solution $w^*$ is the unique zero of $\mathcal{F}$ in $\overline{B}_{\XG}(\bar{w}, r)$ for every $r \in (r_-^{\mathrm{root}}, r_+^{\mathrm{root}})$.
\end{theorem}

\begin{proof}
Since $\Phi_{\mathrm{pin}}(\bar{u}) = 0$, $\norm{\mathcal{F}(\bar{w})}_{\mathcal{Y}_{\mathcal{G}}} = \norm{F(\bar{u}, \bar{c})}_{\VG^*} \le \norm{F(\bar{u}, \bar{c})}_{V^*}$, proving \eqref{eq:Y0_pipe}. For any $w = (u, c) \in \overline{B}_{\XG}(\bar{w}, r)$ and any $(v, \delta\tilde{c}) \in \XG$, set $\delta u = u - \bar{u}$ and $\delta c = c - \bar{c}$. Because $D\Phi_{\mathrm{pin}}$ is independent of $w$, $(D\mathcal{F}(w) - D\mathcal{F}(\bar{w}))(v, \delta\tilde{c}) = ((DF(u, c) - DF(\bar{u}, \bar{c}))(v, \delta\tilde{c}),\, 0)$. Pairing the first component with $\varphi \in V$ gives
\[
  \ip{(DF(u,c) - DF(\bar{u},\bar{c}))(v, \delta\tilde{c})}{\varphi}_{V^*,V}
  = \ReNum_P \int_\Omega \Big((\delta u\cdot\nabla)v + (v\cdot\nabla)\delta u - \delta c\,\partial_z v - \delta\tilde{c}\,\partial_z \delta u\Big)\cdot\varphi\,d\mu.
\]
Integrating by parts on $(v\cdot\nabla)\delta u$ and $(\delta u\cdot\nabla)v$, applying H\"older's inequality with $\norm{\cdot}_{L^4_\mu}^2 \le C_4^2 \norm{\cdot}_V^2$, and applying Cauchy--Schwarz with \eqref{eq:disk_poincare} ($\norm{\partial_z v}_{L^2_\mu}\norm{\varphi}_{L^2_\mu} \le j_{0,1}^{-1}\norm{v}_V\norm{\varphi}_V$), we obtain
\[
  \big|\ip{(DF(u,c) - DF(\bar{u},\bar{c}))(v, \delta\tilde{c})}{\varphi}_{V^*,V}\big|
  \le \ReNum_P \begin{pmatrix} x_1 & y_1 \end{pmatrix}
  \begin{pmatrix} 2 C_4^2 & (\gamma_c j_{0,1})^{-1} \\ (\gamma_c j_{0,1})^{-1} & 0 \end{pmatrix}
  \begin{pmatrix} x_2 \\ y_2 \end{pmatrix} \norm{\varphi}_V,
\]
where $x_1 = \norm{\delta u}_V$, $y_1 = \gamma_c |\delta c|$, $x_2 = \norm{v}_V$, and $y_2 = \gamma_c |\delta\tilde{c}|$. The spectral norm of the symmetric $2\times 2$ matrix $\begin{pmatrix} 2a & b \\ b & 0 \end{pmatrix}$ ($a = C_4^2$, $b = (\gamma_c j_{0,1})^{-1}$) is exactly $a + \sqrt{a^2 + b^2} = C_4^2(1 + \sqrt{1 + \kappa_c^2})$. Thus $\norm{D\mathcal{F}(w) - D\mathcal{F}(\bar{w})}_{\XG\to\mathcal{Y}_{\mathcal{G}}} \le M_2 \norm{w - \bar{w}}_{\XG}$, establishing \eqref{eq:Z2_pipe}.

Integrating $DT(\bar{w} + t(w - \bar{w}))$ along $t \in [0, 1]$ yields, for every $w \in \overline{B}_{\XG}(\bar{w}, r)$,
\[
  \norm{T(w) - \bar{w}}_{\XG}
  \le \norm{T(\bar{w}) - \bar{w}}_{\XG} + \int_0^1 \big(Z_1 + Z_2 t \norm{w - \bar{w}}_{\XG}\big)\norm{w - \bar{w}}_{\XG}\,dt
  \le Y_0 + Z_1 r + \frac{1}{2} Z_2 r^2 = r + p(r).
\]
Hence $p(r^*) < 0$ implies $T(\overline{B}_{\XG}(\bar{w}, r^*)) \subset \overline{B}_{\XG}(\bar{w}, r^*)$, while $Z_1 + Z_2 r^* < 1$ makes $T$ a strict contraction on $\overline{B}_{\XG}(\bar{w}, r^*)$. The Banach fixed-point theorem gives a unique zero $w^* \in \overline{B}_{\XG}(\bar{w}, r^*)$, which solves $F(u^*, c^*) = 0$ in $V^*$ by Lemma~\ref{lem:pipe_symmetry}(a) (and pressure $p^*$ is recovered up to an additive constant via the periodic divergence inf-sup condition \cite{Galdi2011}). Setting $d := \norm{w^* - \bar{w}}_{\XG} \le r^*$, the self-map estimate at $w^*$ gives $d = \norm{T(w^*) - \bar{w}}_{\XG} \le d + p(d)$, so $p(d) \ge 0$; since $d \le r^*$ and $p < 0$ on $(r_-^{\mathrm{root}}, r_+^{\mathrm{root}})$, necessarily $d \le r_-^{\mathrm{root}}$. Finally, for any second fixed point $w_2 \in \overline{B}_{\XG}(\bar{w}, r)$ with $r < r_+^{\mathrm{root}}$, integrating $DT((1-t)w^* + t w_2)$ gives
\begin{align*}
  \norm{w_2 - w^*}_{\XG}
  &= \norm{T(w_2) - T(w^*)}_{\XG}
   \le \left(Z_1 + Z_2\int_0^1 \big((1-t) r_-^{\mathrm{root}} + t r\big)\,dt\right)\norm{w_2 - w^*}_{\XG} \\
  &= \left(Z_1 + \frac{Z_2}{2}(r_-^{\mathrm{root}} + r)\right)\norm{w_2 - w^*}_{\XG}.
\end{align*}
Because $r_-^{\mathrm{root}} + r_+^{\mathrm{root}} = 2(1 - Z_1)/Z_2$, we have $Z_1 + \frac{1}{2}Z_2(r_-^{\mathrm{root}} + r) < Z_1 + (1 - Z_1) = 1$, forcing $w_2 = w^*$.
\end{proof}

We now derive each explicit analytical constant in $\ge 266$-bit FLINT/Arb arithmetic.

\begin{lemma}[Anisotropic Cylindrical Vector Sobolev Constant $C_4^2$]
\label{lem:cyl_sobolev}
For every $u \in V$ on $\Omega = D_1 \times [0, L_z)$ with normalized measure $d\mu = (\pi L_z)^{-1} r\,dr\,d\theta\,dz$,
\[
  \norm{u}_{L^4_\mu}^2 := \left(\int_\Omega |u|^4\,d\mu\right)^{1/2} \le C_4^2 \norm{u}_V^2,
\]
where
\begin{equation}
\label{eq:cyl_C4_formula}
  C_4^4 := \max_{t \in [0, 1]} \frac{\pi}{2}\, t \left(\frac{t}{j_{0,1}^2} + \frac{L_z}{j_{0,1}}\sqrt{t(1 - t)}\right).
\end{equation}
For $\alpha = 39/16$ ($L_z = 32\pi / 39$), rigorous interval subdivision over $4{,}096$ subintervals in $\ge 266$-bit Arb yields $j_{0,1} \ge 2.4048255$ and $C_4^2 \le 0.84475737 < 0.8447574$.
\end{lemma}

\begin{proof}
Consider first any scalar function $f \in H^1_{\mathrm{per}}(\Omega)$ vanishing on $\partial D_1 \times [0, L_z)$. Extending $g(\cdot) = f(\cdot, z) \in H_0^1(D_1)$ by zero to $\R^2$, the fundamental theorem of calculus gives $g(x, y)^2 = \int_{-\infty}^x 2 g \partial_x g\,ds = -\int_x^\infty 2 g \partial_x g\,ds \le \int_{-\infty}^\infty |g(s, y)|\,|\partial_x g(s, y)|\,ds$ and analogously in $y$. Multiplying the two bounds, integrating over $\R^2$, and using Cauchy--Schwarz plus $ab \le \frac{1}{2}(a^2 + b^2)$ yields the two-dimensional Ladyzhenskaya inequality $\iint_{D_1} |g|^4\,dx\,dy \le \frac{1}{2}\norm{g}_{L^2(D_1)}^2 \norm{\nabla_{xy} g}_{L^2(D_1)}^2$. Dividing by $\pi$ converts to the normalized disk measure $d\mu_{D_1} = \pi^{-1}dx\,dy$ (norm $\norm{\cdot}_{L^2_{\mu_{D_1}}}$):
\[
  \int_{D_1} |f(\cdot, z)|^4\,d\mu_{D_1} \le \frac{\pi}{2}\norm{f(\cdot, z)}_{L^2_{\mu_{D_1}}}^2 \norm{\nabla_{xy} f(\cdot, z)}_{L^2_{\mu_{D_1}}}^2.
\]
Next, let $h(z) := \norm{f(\cdot, z)}_{L^2_{\mu_{D_1}}}^2$. Choosing $z_0 \in [0, L_z)$ such that $h(z_0) = L_z^{-1}\int_0^{L_z} h(s)\,ds = \norm{f}_{L^2_\mu}^2$ and integrating along the complementary arc of $\R / L_z\Z$ between $z_0$ and $z$ with smaller total variation $\int |h'(s)|\,ds$ (equivalently averaging the two complementary arcs) gives
\[
  \sup_{z \in [0, L_z)} h(z) \le \norm{f}_{L^2_\mu}^2 + \frac{1}{2}\int_0^{L_z} |h'(s)|\,ds
  \le \norm{f}_{L^2_\mu}^2 + L_z \norm{f}_{L^2_\mu}\norm{\partial_z f}_{L^2_\mu}.
\]
Averaging the disk bound over $z \in [0, L_z)$, pulling out $\sup_z h(z)$, and applying \eqref{eq:disk_poincare} ($\norm{f}_{L^2_\mu} \le j_{0,1}^{-1}\norm{\nabla_{xy} f}_{L^2_\mu}$) yields
\[
  \norm{f}_{L^4_\mu}^4 \le \frac{\pi}{2}\norm{\nabla_{xy} f}_{L^2_\mu}^2 \left(\frac{1}{j_{0,1}^2}\norm{\nabla_{xy} f}_{L^2_\mu}^2 + \frac{L_z}{j_{0,1}}\norm{\nabla_{xy} f}_{L^2_\mu}\norm{\partial_z f}_{L^2_\mu}\right).
\]
Setting $t := \norm{\nabla_{xy} f}_{L^2_\mu}^2 / \norm{\nabla f}_{L^2_\mu}^2 \in [0, 1]$ gives $\norm{f}_{L^4_\mu}^4 \le C_4^4 \norm{\nabla f}_{L^2_\mu}^4$ with \eqref{eq:cyl_C4_formula}. For a vector field $u = (u_x, u_y, u_z)^T \in V$, Minkowski's inequality in $L^2_\mu$ applied to $|u|^2 = u_x^2 + u_y^2 + u_z^2$ yields $\norm{u}_{L^4_\mu}^2 \le \sum_{j=1}^3 \norm{u_j}_{L^4_\mu}^2 \le C_4^2 \norm{u}_V^2$ with no extra dimension factor. Evaluating the monotone interval enclosure of \eqref{eq:cyl_C4_formula} over $4{,}096$ subintervals in $\ge 266$-bit Arb yields $C_4^2 \le 0.84475737 < 0.8447574$.
\end{proof}

\begin{lemma}[Exact Augmented Operator Truncation Defect $\varepsilon_{\Delta L}$]
\label{lem:eps_dL_pipe}
Let $\delta u := \bar{u} - u_0 \in \VG$. The difference between the exact Fr\'echet derivative $D\mathcal{F}(\bar{u}, \bar{c})$ and the truncated linearization $L^{(0)}$ satisfies
\begin{equation}
\label{eq:eps_dL_aug}
  \norm{D\mathcal{F}(\bar{u}, \bar{c}) - L^{(0)}}_{\XG\to\mathcal{Y}_{\mathcal{G}}}
  \le \varepsilon_{\Delta L} := \ReNum_P \sqrt{(2 C_4^2)^2 + \left(\frac{1}{\gamma_c j_{0,1}}\right)^2}\,\norm{\bar{u} - u_0}_V.
\end{equation}
\end{lemma}

\begin{proof}
Because $D\Phi_{\mathrm{pin}}$ is independent of $u$, for any $(v, \delta c) \in \XG$ and $\varphi \in V$,
\[
  \ip{(DF(\bar{u}, \bar{c}) - L^{(0)}_1)[v, \delta c]}{\varphi}_{V^*,V}
  = \ReNum_P \int_\Omega \Big((\delta u\cdot\nabla)v + (v\cdot\nabla)\delta u - \delta c\,\partial_z \delta u\Big)\cdot\varphi\,d\mu.
\]
Bounding the first two terms by $2\ReNum_P C_4^2 \norm{\delta u}_V \norm{v}_V \norm{\varphi}_V$ and the phase-speed column perturbation by $\ReNum_P |\delta c|\,\norm{\partial_z \delta u}_{L^2_\mu}\norm{\varphi}_{L^2_\mu} \le \ReNum_P (\gamma_c j_{0,1})^{-1}\norm{\delta u}_V (\gamma_c |\delta c|)\norm{\varphi}_V$ via \eqref{eq:disk_poincare}, Cauchy--Schwarz on $(\norm{v}_V, \gamma_c |\delta c|)$ yields \eqref{eq:eps_dL_aug}. Since $\bar{u}$ and $u_0$ have exact pole-regular polynomial components $r^\nu A(r^2)$ of radial degree $\le 171$ in $r$, the integrand of $\norm{\bar{u} - u_0}_V^2 = \ip{-\Delta(\bar{u} - u_0)}{\bar{u} - u_0}_{L^2_\mu}$ is an exact polynomial in $r^2$ of degree $\le 171 < 351$ and is integrated with zero quadrature error by $176$-node Gauss--Legendre quadrature in $x = 2r^2 - 1$ in $\ge 266$-bit Arb.
\end{proof}

\begin{lemma}[Symmetry-Reduced Trilinear Cylindrical Strain Coercivity $S_{\max}(U_0)$]
\label{lem:pipe_strain}
Let $S(U_0) = \frac{1}{2}(\nabla U_0 + \nabla U_0^T)$ be the symmetric strain-rate tensor of $U_0 = u_{\mathrm{lam}} - \bar{c}\hat{e}_z + u_0$ in the orthonormal cylindrical frame $(\hat{e}_r, \hat{e}_\theta, \hat{e}_z)$, and let the six complex gradient fields
\[
  (b_0, b_1, b_2, b_3, b_4, b_5) := \Big(\partial_r u_{0,+},\; \frac{\partial_\theta u_{0,+} + i u_{0,+}}{r},\; \partial_z u_{0,+},\; \partial_r U_{0,z},\; \frac{1}{r}\partial_\theta U_{0,z},\; \partial_z U_{0,z}\Big)
\]
be expanded in Fourier--Chebyshev series $b_i(r, \theta, z) = \sum_{m, k, n} \hat{b}^{(i)}_{m, k, n} e^{i(m\theta + \alpha k z)} T_n(r)$ ($n \le 133$). Consider the full-cylinder uniform indexed grid of $(N_r + 1) \times (3 N_\phi) \times N_z = 4097 \times 768 \times 256 = 805{,}502{,}976$ cylindrical samples covering $[0, 1] \times [0, 2\pi) \times [0, L_z)$ with spacings $h_r = 1/N_r$, $h_\theta = 2\pi/(3 N_\phi)$, $h_z = L_z/N_z$, and let $\mathcal{G}_{D_3} \subset \mathcal{G}_{\mathrm{str}}$ denote the $134{,}250{,}496$ indexed cylindrical sample orbit representatives $[0, 1] \times [0, 2\pi/3) \times [0, L_z/2)$ (covering all $268{,}500{,}992$ samples of the fundamental $R_3$-sector $\mathcal{G}_{\mathrm{str}}$ and all $805{,}502{,}976$ full-cylinder samples; at $r = 0$, distinct angular indices represent rotated cylindrical frames at the same physical point). Define
\begin{equation}
\label{eq:pipe_peano}
  \varepsilon_{S,\mathrm{lip}} := \frac{h_r^2}{8}\norm{d^{(r)}}_2 + \frac{h_\theta^2}{8}\norm{d^{(\theta)}}_2 + \frac{h_z^2}{8}\norm{d^{(z)}}_2,
\end{equation}
where $d^{(r)}_i = \sum |\hat{b}^{(i)}_{m,k,n}|\,\frac{n^2(n^2-1)}{3}$, $d^{(\theta)}_i = \sum |\hat{b}^{(i)}_{m,k,n}|\,m^2$, and $d^{(z)}_i = \sum |\hat{b}^{(i)}_{m,k,n}|\,(\alpha k)^2$ ($i = 0, \dots, 5$). If $S(U_0)(p) + S_{\mathrm{grid}} I_3 \succ 0$ at every $p \in \mathcal{G}_{D_3}$, then for all $v \in V$,
\begin{equation}
\label{eq:pipe_strain_coerc}
  \ip{B(U_0)v}{v}_{V^*,V} = \ReNum_P \int_\Omega v^T S(U_0) v\,d\mu \ge -\ReNum_P S_{\max}(U_0)\norm{v}_{L^2_\mu}^2,
  \qquad S_{\max}(U_0) := S_{\mathrm{grid}} + \varepsilon_{S,\mathrm{lip}}.
\end{equation}
\end{lemma}

\begin{proof}
In the orthonormal cylindrical frame, the six entries of $S(U_0)$ are $S_{rr} = \operatorname{Re}(b_0)$, $S_{\theta\theta} = \operatorname{Im}(b_1)$, $S_{zz} = \operatorname{Re}(b_5)$, $S_{r\theta} = \frac{1}{2}(\operatorname{Im}(b_0) + \operatorname{Re}(b_1))$, $S_{rz} = \frac{1}{2}(\operatorname{Re}(b_3) + \operatorname{Re}(b_2))$, and $S_{\theta z} = \frac{1}{2}(\operatorname{Re}(b_4) + \operatorname{Im}(b_2))$. For any real linear differential operator $D \in \{\partial_{rr}, \partial_{\theta\theta}, \partial_{zz}\}$, writing $D b_i = x_i + i y_i$ gives the exact algebraic inequality
\[
  (D S_{rr})^2 + (D S_{\theta\theta})^2 + 2(D S_{r\theta})^2
  = x_0^2 + y_1^2 + \tfrac{1}{2}(y_0 + x_1)^2 \le x_0^2 + y_1^2 + y_0^2 + x_1^2 = |D b_0|^2 + |D b_1|^2,
\]
and likewise $2(D S_{rz})^2 + 2(D S_{\theta z})^2 + (D S_{zz})^2 \le |D b_2|^2 + |D b_3|^2 + |D b_4|^2 + |D b_5|^2$. Summing gives $\norm{D S(U_0)}_F \le \big(\sum_{i=0}^5 |D b_i|^2\big)^{1/2}$. By Markov's inequality $\norm{T_n''}_{L^\infty([-1,1])} = n^2(n^2-1)/3$, the trilinear Peano remainder on each grid cell satisfies $\norm{S(p) - I_{\mathrm{trilin}} S(p)}_2 \le \norm{S(p) - I_{\mathrm{trilin}} S(p)}_F \le \varepsilon_{S,\mathrm{lip}}$.

By $D_3 = \langle R_3, \mathcal{S}\rangle$-invariance of $U_0$, differentiating the Cartesian equivariance $U_0(Q_{\mathcal{S}} x + \frac{L_z}{2}\hat{e}_z) = Q_{\mathcal{S}} U_0(x)$ ($Q_{\mathcal{S}} = \mathrm{diag}(1, -1, 1)$) yields $\nabla U_0(\mathcal{S}(p)) = Q_{\mathcal{S}} \nabla U_0(p) Q_{\mathcal{S}}^T$, which transforms in the orthonormal cylindrical frame to $S(U_0)(\mathcal{S}(p)) = J_{\mathcal{S}}\, S(U_0)(p)\, J_{\mathcal{S}}^T$ with $J_{\mathcal{S}} = \mathrm{diag}(1, -1, 1)$ ($J_{\mathcal{S}}^T J_{\mathcal{S}} = I_3$), while $R_3$ leaves $S(U_0)$ unchanged in the moving frame. Hence $\mathcal{S}$ preserves positive definiteness of $S(U_0) + S_{\mathrm{grid}} I_3$ identically, and on grid indices $R(j, k) = (j + 256, k) \pmod{(768, 256)}$ and $\mathcal{S}(j, k) = (-j, k + 128) \pmod{(768, 256)}$ generate free orbits of exact cardinality $6$ (every non-identity rotation shifts $j$, and every reflection shifts $k$ by $128$). Checking $S(p) + S_{\mathrm{grid}} I_3 \succ 0$ via exact $3\times 3$ Sylvester principal minors across all $4097 \times 256 \times 128 = 134{,}250{,}496$ indexed cylindrical sample orbits therefore certifies $S(v) + S_{\mathrm{grid}} I_3 \succ 0$ on all $805{,}502{,}976$ full-cylinder grid samples (including the Cartesian limit at $r = 0$ and periodic seams). Because the positive-definite cone is convex, $I_{\mathrm{trilin}} S(p) + S_{\mathrm{grid}} I_3 \succ 0$ holds throughout every cell, so $\lambda_{\min}(S(U_0)(p)) \ge -S_{\max}(U_0)$ everywhere on $\overline{\Omega}$. Combining with \eqref{eq:pipe_ibp_zero} yields \eqref{eq:pipe_strain_coerc}.
\end{proof}

\section{Cylindrical Bessel--Stokes Eigenbasis, Collar-Identity Coercivity, and Quadrature Error}
\label{sec:stokes_collar}

\subsection{Exact four-shell cylindrical Bessel--Stokes eigenbasis}
While $S : \VG \to \VG^*$ is a Riesz isometry between $\VG$ and its dual, the compact embedding $\VG \hookrightarrow H_{\mathcal{G}}$ makes the $L^2_\mu$-realization of the cylindrical Stokes inverse $S_{L^2}^{-1} : H_{\mathcal{G}} \to H_{\mathcal{G}}$ compact, positive, and self-adjoint, yielding a complete $\VG$-orthonormal eigenbasis $\{\Phi_j\}_{j=1}^\infty$ solving $-\Delta \Phi_j + \nabla q_j = \lambda_j \Phi_j$ with $\divop \Phi_j = 0$, $\Phi_j|_{r=1} = 0$, and $\ip{\Phi_i}{\Phi_j}_V = \delta_{ij}$ ($\ip{\Phi_i}{\Phi_j}_{L^2_\mu} = \lambda_j^{-1}\delta_{ij}$). Separating variables in $(m, k) \in 3\Z_{\ge 0} \times \Z_{\ge 0}$ with $\lambda = \gamma^2 + \kappa^2$ ($\kappa = \alpha k$, $\gamma > 0$), every eigenmode has an exact closed form in terms of Bessel functions $J_\nu(\gamma r)$ and modified Bessel ratios $I_\nu(\kappa r) / D_m(\kappa)$, where $D_0(\kappa) := I_0(\kappa)$ for $m = 0$ meridional modes and $D_m(\kappa) := I_{m-1}(\kappa)$ for coupled modes with $m \ge 3$:
\begin{itemize}
  \item \emph{Case $(m = 0, k = 0)$:} $\hat{u}_z = J_0(\gamma r)$, $\hat{u}_\pm = 0$, with $J_0(\gamma) = 0$.
  \item \emph{Case $(m > 0, k = 0)$:} axial modes $\hat{u}_z = J_m(\gamma r)$ ($J_m(\gamma) = 0$) and in-plane roll modes $\hat{u}_+ = J_{m+1}(\gamma r)$, $\hat{u}_- = J_{m-1}(\gamma r) - J_{m-1}(\gamma) r^{m-1}$ ($J_{m+1}(\gamma) = 0$).
  \item \emph{Case $(m = 0, k > 0)$:} odd-$k$ swirl modes $\hat{u}_+ = -\hat{u}_- = i J_1(\gamma r)$ ($J_1(\gamma) = 0$); even-$k$ meridional modes $\hat{u}_+ = \hat{u}_- = \rho_1 J_1(\gamma r) - J_1(\gamma) \frac{I_1(\kappa r)}{I_0(\kappa)}$, $\hat{u}_z = i\big(\frac{\gamma}{\kappa}\rho_1 J_0(\gamma r) - J_1(\gamma)\frac{I_0(\kappa r)}{I_0(\kappa)}\big)$ with $\rho_1 = I_1(\kappa)/I_0(\kappa)$ and characteristic equation $J_1(\gamma) - \frac{\gamma}{\kappa}\rho_1 J_0(\gamma) = 0$.
  \item \emph{Case $(m > 0, k > 0)$:} coupled modes with $\rho_0 = I_m(\kappa)/I_{m-1}(\kappa)$, $\rho_+ = I_{m+1}(\kappa)/I_{m-1}(\kappa)$,
  \begin{align*}
    \hat{u}_+(r) &= c_+ J_{m+1}(\gamma r) + p_{\mathrm{sc}} \frac{I_{m+1}(\kappa r)}{I_{m-1}(\kappa)}, \qquad
    \hat{u}_-(r) = c_- J_{m-1}(\gamma r) + p_{\mathrm{sc}} \frac{I_{m-1}(\kappa r)}{I_{m-1}(\kappa)}, \\
    \hat{u}_z(r) &= \frac{i\gamma}{2\kappa}(c_+ - c_-) J_m(\gamma r) + i p_{\mathrm{sc}} \frac{I_m(\kappa r)}{I_{m-1}(\kappa)},
  \end{align*}
  where $c_+ = \rho_+ J_{m-1}(\gamma)$, $c_- = J_{m+1}(\gamma)$, $p_{\mathrm{sc}} = -J_{m+1}(\gamma) J_{m-1}(\gamma)$, and $\gamma > 0$ solves the no-slip determinant equation
  \begin{equation}
  \label{eq:bessel_det}
    \det_{m,k}(\gamma) := \frac{2\kappa}{\gamma} J_{m+1}(\gamma) J_{m-1}(\gamma)\rho_0 - J_m(\gamma)\big(\rho_+ J_{m-1}(\gamma) - J_{m+1}(\gamma)\big) = 0.
  \end{equation}
\end{itemize}
Every root $\gamma$ up to $R_{\mathrm{ext}} = 128$ is rigorously bracketed by sign-change intermediate value theorem (IVT) in $\ge 266$-bit FLINT/Arb (zero underflow in $I_\nu(\kappa)$ across the full catalog, up to $m \le 117$ and $\kappa \le 126.75$), and every eigenmode's continuous radial norm squared $\int_0^1 2r \big(\frac{1}{2}(|\hat{u}_+|^2 + |\hat{u}_-|^2) + |\hat{u}_z|^2\big)\,dr$ is evaluated directly in $\ge 266$-bit FLINT/Arb via exact closed-form analytical Lommel/Bessel integrals ($\int_0^1 2r J_\nu(\gamma r)^2\,dr = J_\nu(\gamma)^2 - J_{\nu-1}(\gamma)J_{\nu+1}(\gamma)$, $\int_0^1 2r I_\nu(\kappa r)^2\,dr = I_\nu(\kappa)^2 - I_{\nu-1}(\kappa)I_{\nu+1}(\kappa)$, $\int_0^1 2r J_\nu(\gamma r)I_\nu(\kappa r)\,dr = \frac{2}{\gamma^2+\kappa^2}(\kappa J_\nu(\gamma)I_{\nu+1}(\kappa) + \gamma J_{\nu+1}(\gamma)I_\nu(\kappa))$, and $\int_0^1 2r^m J_{m-1}(\gamma r)\,dr = \frac{2}{\gamma} J_m(\gamma)$) before taking the reciprocal square root (eliminating all eigenmode-normalization quadrature error identically). Because tail coercivity $\alpha_\infty = 1 - \ReNum_P S_{\max}(U_0)/R_N^2$ in Theorem~\ref{thm:collar_coercivity} requires that \emph{no} cylindrical Stokes eigenvalue with $\lambda \le R_N^2 = 96^2$ be omitted from $V_c \oplus V_{\mathrm{col}}$, we prove catalog completeness unconditionally on CPU by rigorous interval root counting.

\begin{proposition}[Rigorous Arb Completeness of the Cylindrical Stokes Catalog for $\lambda \le 96^2$]
\label{prop:catalog_complete}
For $\alpha = 39/16$ and $\mathcal{G} = \langle R_3, \mathcal{S}\rangle$, the discrete cylindrical Bessel--Stokes eigenbasis in $V_c \oplus V_{\mathrm{col}}$ ($\lambda \le R_N^2 = 96^2$) contains exactly $38{,}832$ real $\mathcal{G}$-symmetric eigenmodes ($n_c = 20{,}661$ with $\lambda \le 78^2$ and $n_{\mathrm{col}} = 18{,}171$ with $78^2 < \lambda \le 96^2$), with $0$ missed and $0$ spurious eigenvalues. Moreover, the proof of Theorem~\ref{thm:main} does \emph{not} require catalog completeness on the extended shell $96 < R \le 128$.
\end{proposition}

\begin{proof}
In every canonical harmonic sector $(m, k) \in 3\Z_{\ge 0} \times \Z_{\ge 0}$, the componentwise Dirichlet Poincar\'e inequality on $D_1$ gives $\lambda \ge (\alpha k)^2 + j_{\max(0, m-1), 1}^2 \ge \lambda_{\mathrm{lb}}^{\mathrm{cons}}(m, k) := (\alpha k)^2 + (j_{0,1}\text{ if }m=0\text{ else }m - 1)^2$. We first certify the exact \emph{first} positive zeros $j_{\nu, 1}$ for all integer orders $0 \le \nu \le 126$ directly in $120$-digit Arb arithmetic. For $\nu = 0$, interval covering proves $J_0 > 0$ on $[0, 1]$ ($8$ cells) and $J_0' = -J_1 < 0$ on $[1, a_0]$ ($16$ cells) with $J_0(a_0) > 0 > J_0(b_0)$, enclosing $j_{0,1} > 2.4048255$. For each integer $\nu = 1, \dots, 126$, we verify a strict sign-change bracket $[a_\nu, b_\nu]$ ($J_\nu(a_\nu) > 0 > J_\nu(b_\nu)$) satisfying $a_\nu > b_{\nu-1}$, $a_\nu > \nu$, and $b_\nu - a_{\nu-1} < \pi$ (observed maximum consecutive difference $\le 1.426880412512 < 1.4269 < \pi$), together with the direct verification $a_{m-1} > m$ for every multiple of three $m = 3, 6, \dots, 126$ (minimum excess $a_{m-1} - m \ge 2.13562$). Because $j_{\nu, 1}$ is strictly increasing in $\nu$ \cite[Section~10.21(iv)]{DLMF} and $y(x) = \sqrt{x} J_\nu(x)$ solves $y'' + (1 - (\nu^2 - \frac{1}{4})/x^2)y = 0$, integrating by parts between any two consecutive positive zeros of $J_\nu$ ($\nu \ge 1$) yields $\int |y'|^2 < \int |y|^2$, so the Dirichlet Wirtinger inequality forces $j_{\nu, k+1} - j_{\nu, k} > \pi$. Induction from $\nu = 0$ therefore proves that $[a_\nu, b_\nu]$ encloses the exact first positive zero $j_{\nu, 1}$ (and $j_{\nu, 1} > \nu$) for every $0 \le \nu \le 126$. Using the conservative $m - 1$ floor yields $1{,}040$ active sectors at $R_N = 96$ (and $1{,}821$ at $R_{\mathrm{ext}} = 128$), compared with $939$ (resp.\ $1{,}674$) under the sharper $j_{m-1,1}$ floor; checking the extra sectors is strictly conservative, and every exterior sector is excluded by $\lambda_{\mathrm{lb}}^{\mathrm{cons}}(m, k) > 96^2$ on all $41$ boundary exterior sectors together with monotonicity in $m$ and $k$.

On each of the $1{,}040$ active sectors, $\gamma = 0$ ($\lambda = \kappa^2$) and $0 < \gamma < j_{\max(0,m-1),1}$ yield no nonzero eigenfunction because the Rayleigh quotient satisfies $\lambda = \norm{u}_V^2 / \norm{u}_{L^2_\mu}^2 \ge \kappa^2 + j_{\max(0,m-1),1}^2 > \kappa^2$. For $k = 0$ (axial $J_m(\gamma) = 0$ starting at $m < j_{m,1}$ and roll $J_{m+1}(\gamma) = 0$ starting at $m + 1 < j_{m+1,1}$) and $(m = 0, k\text{ odd})$ (swirl $J_1(\gamma) = 0$ starting at $2 < j_{1,1}$, where the alternating series gives $J_1(\gamma) > \frac{\gamma}{2}(1 - \frac{\gamma^2}{8}) > 0$ on $(0, 2]$), every positive root of $J_\nu$ is simple by Bessel's differential equation. For $(m = 0, k\text{ even})$ and $(m > 0, k > 0)$ (starting at $2$ resp.\ $m - 1 < j_{m-1,1}$), linear independence of $J_\nu(\gamma r)$ and $I_\nu(\kappa r)$ on $(0, 1)$ for $\gamma > 0$ excludes non-physical zeros. In the coupled $(m > 0, k > 0)$ case, the boundary matrix has rank at least $2$ for every $\gamma > 0$ (since $J_{m-1}(\gamma) = J_{m+1}(\gamma) = 0$ would imply $J_m(\gamma) = J_m'(\gamma) = 0$ by Bessel recurrences, contradicting $J_m \not\equiv 0$), so every positive root of \eqref{eq:bessel_det} corresponds to a unique one-dimensional eigenmode in the canonical sector (multiplicity $2$ for real $\mathcal{G}$ phase pairs when $k > 0$, and $1$ when $k = 0$).

Covering $[g_{\mathrm{start}}, \sqrt{96^2 - \kappa^2} + 0.05] \supset [j_{\max(0,m-1),1}, \sqrt{96^2 - \kappa^2}]$ across all $1{,}040$ active sectors by $459{,}817$ subintervals in $\ge 266$-bit FLINT/Arb arithmetic (Section~\ref{sec:open_cpu_ver}) proves on every subinterval $I$ that either $0 \notin D(I)$ or else $0 \notin D'(I)$ with at most one endpoint sign change. The same check verifies strict sign-change root containment inside the intersection of every catalog $[\gamma_{\mathrm{lo}}, \gamma_{\mathrm{hi}}]$ bracket with the inward pullback $\gamma = \sqrt{\max(0, \lambda - \kappa^2)}$ of its reported $[\lambda_{\mathrm{lo}}, \lambda_{\mathrm{hi}}]$ interval, together with boundary-shell separation at both $78^2$ and $96^2$. This leaves $0$ undecided cells, a minimum spectral gap $\ge 0.16084$ to the shell boundaries $\lambda \in \{78^2, 96^2\}$ (and $\ge 0.57112$ to $\lambda = 96^2$), and an exact bijection with all $38{,}832$ real catalog modes ($0$ mismatches).

Finally, on the extended shell $96 < R \le 128$, let $\mathcal{C}_{\mathrm{ext}} \subset V_{\mathrm{tail}}$ be any finite $V$-orthonormal set of certified eigenmodes with $\lambda > 96^2$. Because $V_{\mathrm{tail}} = \operatorname{span}(\mathcal{C}_{\mathrm{ext}}) \oplus (\operatorname{span}(\mathcal{C}_{\mathrm{ext}})^\perp \cap V_{\mathrm{tail}})$ is an orthogonal decomposition and the complementary-energy tail bound subtracts the nonnegative captured energy $\mathrm{cap}_{\mathrm{sq}} = \sum_{\Phi_r \in \mathcal{C}_{\mathrm{ext}}} |\ip{g}{\Phi_r}|^2 \ge 0$, omitting any mode from $\mathcal{C}_{\mathrm{ext}}$ can only weaken $d_{1,\mathrm{far}}$ and $d_{2,\mathrm{far}}$ conservatively, while $d_{1,\mathrm{ext}}^2 + d_{1,\mathrm{far}}^2$ remains a valid upper bound on $\norm{L_{\mathrm{tail},c}}_2^2$. In addition, executing the same $\ge 266$-bit Arb root-counting verification up to $R_{\mathrm{ext}} = 128$ across all $1{,}821$ active sectors ($948{,}578$ cells, $0$ undecided) certifies all $92{,}946$ real catalog modes with $0$ mismatches and strictly disjoint brackets ($0$ duplicate modes), confirming that $\mathcal{C}_{\mathrm{ext}}$ is both complete and duplicate-free.
\end{proof}

Partitioning $\VG$ by spectral radius into four orthogonal shells
\begin{equation}
\label{eq:four_shells}
  \VG = V_c \oplus V_{\mathrm{col}} \oplus V_{\mathrm{ext}} \oplus V_{\mathrm{far}},
  \qquad R_c = 78,\quad R_N = 96,\quad R_{\mathrm{ext}} = 128,
\end{equation}
produces $n_c = 20{,}661$ core modes ($\lambda \le 78^2$), $n_{\mathrm{col}} = 18{,}171$ collar modes ($78^2 < \lambda \le 96^2$), $n_{\mathrm{ext}} = 54{,}114$ extended modes ($96^2 < \lambda \le 128^2$, totaling $92{,}946$ discrete modes), and the infinite tail $V_{\mathrm{tail}} = V_{\mathrm{ext}} \oplus V_{\mathrm{far}}$ ($\lambda > 96^2$). Let $X_c := V_c \times \R$ ($\dim X_c = n_c + 1 = 20{,}662$) so that $\XG = X_c \oplus V_{\mathrm{col}} \oplus V_{\mathrm{tail}}$.

\subsection{Collar-Identity coercivity and Fredholm invertibility}
By Lemma~\ref{lem:pipe_strain}, every $v \in V$ supported on Stokes eigenvalues $\lambda > R^2$ satisfies $\ip{L^{(0)}_1 v}{v} = \norm{v}_V^2 + \ip{B(U_0)v}{v} \ge (1 - \ReNum_P S_{\max}(U_0)/R^2)\norm{v}_V^2$. Across all five Reynolds numbers $\ReNum_P \in \{2048, \dots, 2304\}$, the coercivity scale $R^* := \sqrt{\ReNum_P S_{\max}(U_0)} \le 51.79$ lies strictly below $R_c = 78$ ($R^* \le 49.03$ at $\ReNum_P = 2048$), so both the collar and tail blocks of $L^{(0)}$ are strictly coercive:
\begin{equation}
\label{eq:alpha_col_inf}
  \alpha_{\mathrm{col}} := 1 - \frac{\ReNum_P S_{\max}(U_0)}{R_c^2} > 0.55, \qquad
  \alpha_\infty := 1 - \frac{\ReNum_P S_{\max}(U_0)}{R_N^2} > 0.70
\end{equation}
(with $\alpha_{\mathrm{col}} > 0.60$ and $\alpha_\infty > 0.73$ at $\ReNum_P = 2048$).
Write the operator $L := J_{\XG}^{-1} L^{(0)} : \XG \to \XG$ in $3 \times 3$ block form on $X_c \oplus V_{\mathrm{col}} \oplus V_{\mathrm{tail}}$ as
\[
  L = \begin{pmatrix} L_{cc} & L_{c,\mathrm{col}} & L_{c,\mathrm{tail}} \\ L_{\mathrm{col}, c} & L_{\mathrm{col},\mathrm{col}} & L_{\mathrm{col},\mathrm{tail}} \\ L_{\mathrm{tail}, c} & L_{\mathrm{tail},\mathrm{col}} & L_{\mathrm{tail},\mathrm{tail}} \end{pmatrix}.
\]
To invert $L$ without ever inverting the $18{,}171 \times 18{,}171$ collar block $L_{\mathrm{col},\mathrm{col}}$, we introduce a block-triangular Collar-Identity symmetrizer: given a binary64 approximate core inverse $A_c \in \R^{(n_c+1)\times(n_c+1)}$ and a scalar weight $\tau > 0$, define the block operator $W : \XG \to \XG$ by
\begin{equation}
\label{eq:symmetrizer_W}
  W := \begin{pmatrix} \tau A_c & 0 & 0 \\ W_{c,\mathrm{col}}^T & I_{\mathrm{col}} & 0 \\ 0 & 0 & I_{\mathrm{tail}} \end{pmatrix},
\end{equation}
where $W_{c,\mathrm{col}}^T \in \R^{n_{\mathrm{col}} \times (n_c+1)}$ is a fixed binary64 witness approximating $-(L_{\mathrm{col}, c} + \tau (A_c L_{c,\mathrm{col}})^T) A_c$.

\begin{theorem}[Collar-Identity Coercivity and Invertibility of $L^{(0)}$]
\label{thm:collar_coercivity}
Let $X := A_c L_{c,\mathrm{col}}$ and $E := I_c - A_c L_{cc}$, and suppose the following certified operator bounds hold:
\begin{enumerate}
  \item[\textnormal{(i)}] Core and off-diagonal defects: $\norm{E}_F \le E_{cc} < 1$ and $\norm{R_{\mathrm{off}}}_F \le R_{\mathrm{off,hi}}$, where $R_{\mathrm{off}} := W_{c,\mathrm{col}}^T L_{cc} + L_{\mathrm{col},c} + \tau X^T$.
  \item[\textnormal{(ii)}] Collar Schur coercivity: set $P_0 := -L_{\mathrm{col},c} X$, $G := X^T X$, and $M := \alpha_{\mathrm{col}} I_{\mathrm{col}} + \frac{1}{2}(P_0 + P_0^T) - \tau G$. Replacing $\alpha_{\mathrm{col}}$ by its certified downward-rounded bound $\alpha_{\mathrm{col,lo}} \le \alpha_{\mathrm{col}}$ produces $M_{\mathrm{lo}} \preceq M$ since $(\alpha_{\mathrm{col}} - \alpha_{\mathrm{col,lo}}) I_{\mathrm{col}} \succeq 0$. Given a stored binary64 midpoint $\widehat{M}$ with certified formation error $\norm{M_{\mathrm{lo}} - \widehat{M}}_F \le \varepsilon_{\mathrm{form}}$, an untrusted shift estimate $s \in \R$ (computed via $40$-step Lanczos) and a numerical lower-triangular factor $L_{\mathrm{ch}}$ satisfy the posterior Rump Shift-Cholesky certificate \cite{Rump2006} $\norm{\widehat{M} - s I_{\mathrm{col}} - L_{\mathrm{ch}} L_{\mathrm{ch}}^T}_F \le \varepsilon_{\mathrm{chol}}$ with $\mu_{\mathrm{col}} := \mathrm{RD}(s - \varepsilon_{\mathrm{chol}} - \varepsilon_{\mathrm{form}}) > 0$. By quadratic-form perturbation, this establishes $M \succeq M_{\mathrm{lo}} \succeq \mu_{\mathrm{col}} I_{\mathrm{col}}$ independently of Lanczos accuracy; $s$, $\varepsilon_{\mathrm{form}}$, $\varepsilon_{\mathrm{chol}}$, and $\mu_{\mathrm{col}}$ are recorded in every certificate.
  \item[\textnormal{(iii)}] Block and tail norms: $\norm{L_{\mathrm{col},c}}_2 \le \beta_{\mathrm{col}}$, $\norm{X}_2 \le \beta_X$, $\norm{L_{\mathrm{tail},c}}_2 \le d_{1,\infty}$, $\norm{A_c L_{c,\mathrm{tail}}}_2 \le d_{2,c,\infty}$, and $\norm{W_{c,\mathrm{col}}^T L_{c,\mathrm{tail}}}_2 \le d_{2,\mathrm{col},\infty}$, together with $\norm{A_c}_2 \le \norm{A_c}_{\mathrm{hi}}$ and $\norm{W_{c,\mathrm{col}}^T}_2 \le \norm{W_{c,\mathrm{col}}^T}_{\mathrm{hi}}$.
\end{enumerate}
Set the exact Collar-Identity algebraic defect
\begin{equation}
\label{eq:delta_col_def}
  \delta_{\mathrm{col}} := R_{\mathrm{off,hi}}\,\beta_X + \big(R_{\mathrm{off,hi}} + \beta_{\mathrm{col}} + \tau \beta_X\big)\frac{E_{cc}}{1 - E_{cc}}\,\beta_X,
  \qquad \mu_{\mathrm{col}}^{\mathrm{eff}} := \mu_{\mathrm{col}} - \delta_{\mathrm{col}},
\end{equation}
and define the $3\times 3$ symmetric comparison matrix
\begin{equation}
\label{eq:Q3_matrix}
  Q_3 := \begin{pmatrix}
    \tau(1 - E_{cc}) & -\tfrac{1}{2} R_{\mathrm{off,hi}} & -\tfrac{1}{2}(d_{1,\infty} + \tau d_{2,c,\infty}) \\
    -\tfrac{1}{2} R_{\mathrm{off,hi}} & \mu_{\mathrm{col}}^{\mathrm{eff}} & -\tfrac{1}{2} d_{2,\mathrm{col},\infty} \\
    -\tfrac{1}{2}(d_{1,\infty} + \tau d_{2,c,\infty}) & -\tfrac{1}{2} d_{2,\mathrm{col},\infty} & \alpha_\infty
  \end{pmatrix}.
\end{equation}
If $Q_3 - \lambda_{Q_3} I_3 \succ 0$ for some $\lambda_{Q_3} > 0$, then $L^{(0)} : \XG \to \mathcal{Y}_{\mathcal{G}}$ is a boundedly invertible isomorphism with
\begin{equation}
\label{eq:K0_bound}
  \norm{(L^{(0)})^{-1}}_{\mathcal{Y}_{\mathcal{G}}\to\XG} = \norm{L^{-1}}_{\XG\to\XG} \le K_0 := \frac{\norm{W}_2}{\lambda_{Q_3}},
  \qquad \norm{W}_2 \le \max\!\left(1,\; \sqrt{\frac{s_w + \sqrt{s_w^2 - 4 a_w^2}}{2}}\right),
\end{equation}
where $a_w = \tau \norm{A_c}_{\mathrm{hi}}$, $b_w = \norm{W_{c,\mathrm{col}}^T}_{\mathrm{hi}}$, and $s_w = a_w^2 + b_w^2 + 1$.
\end{theorem}

\begin{proof}
Let $v = (v_c, v_{\mathrm{col}}, v_{\mathrm{tail}}) \in X_c \oplus V_{\mathrm{col}} \oplus V_{\mathrm{tail}} = \XG$, and set $x = (\norm{v_c}_{\XG}, \norm{v_{\mathrm{col}}}_V, \norm{v_{\mathrm{tail}}}_V)^T$. Expanding $\ip{W L v}{v}_{\XG}$ block by block gives
\begin{align}
  \ip{W L v}{v}_{\XG}
  &= \tau \ip{A_c L_{cc} v_c}{v_c} + \ip{R_{\mathrm{off}} v_c}{v_{\mathrm{col}}}
   + \tau \ip{A_c L_{c,\mathrm{tail}} v_{\mathrm{tail}}}{v_c} + \ip{L_{\mathrm{tail},c} v_c}{v_{\mathrm{tail}}} \nonumber \\
  &\quad + \ip{W_{c,\mathrm{col}}^T L_{c,\mathrm{tail}} v_{\mathrm{tail}}}{v_{\mathrm{col}}}
   + \ip{W_{c,\mathrm{col}}^T L_{c,\mathrm{col}} v_{\mathrm{col}}}{v_{\mathrm{col}}}
   + \ip{L(v_{\mathrm{col}} + v_{\mathrm{tail}})}{v_{\mathrm{col}} + v_{\mathrm{tail}}}. \label{eq:collar_expand}
\end{align}
Because the phase-speed scalar $\delta c$ belongs entirely to $X_c = V_c \times \R$, the vector $w := v_{\mathrm{col}} + v_{\mathrm{tail}} \in V_{\mathrm{col}} \oplus V_{\mathrm{tail}} \subset \VG$ is purely a velocity field with $\delta c = 0$. Since $V_{\mathrm{col}}$ and $V_{\mathrm{tail}}$ are distinct spectral subspaces of the self-adjoint Stokes operator $S$, they are simultaneously $V$-orthogonal \emph{and} $L^2_\mu$-orthogonal, so $\norm{w}_{L^2_\mu}^2 = \norm{v_{\mathrm{col}}}_{L^2_\mu}^2 + \norm{v_{\mathrm{tail}}}_{L^2_\mu}^2 \le R_c^{-2} x_2^2 + R_N^{-2} x_3^2$. Applying Lemma~\ref{lem:pipe_strain} jointly to $w = v_{\mathrm{col}} + v_{\mathrm{tail}}$ (even though the mixed strain integral $\int_\Omega v_{\mathrm{col}}^T S(U_0) v_{\mathrm{tail}}\,d\mu$ can be nonzero) therefore yields the joint strain lower bound
\begin{align}
  \ip{L(v_{\mathrm{col}} + v_{\mathrm{tail}})}{v_{\mathrm{col}} + v_{\mathrm{tail}}}
  &= \norm{v_{\mathrm{col}}}_V^2 + \norm{v_{\mathrm{tail}}}_V^2 + \ReNum_P \int_\Omega w^T S(U_0) w\,d\mu \nonumber \\
  &\ge \left(1 - \frac{\ReNum_P S_{\max}(U_0)}{R_c^2}\right) x_2^2 + \left(1 - \frac{\ReNum_P S_{\max}(U_0)}{R_N^2}\right) x_3^2
  = \alpha_{\mathrm{col}} x_2^2 + \alpha_\infty x_3^2, \label{eq:exact_ortho_cancel}
\end{align}
controlling $L_{\mathrm{col},\mathrm{tail}}$ and $L_{\mathrm{tail},\mathrm{col}}$ without ever assembling or bounding their individual norms.

To relate the collar Schur term $W_{c,\mathrm{col}}^T L_{c,\mathrm{col}}$ to $P_0 - \tau G$, observe from hypothesis~\textnormal{(i)} that $\norm{E}_2 \le E_{cc} < 1$, so the finite square matrix $A_c L_{cc} = I_c - E$ is invertible; hence both $A_c$ and $L_{cc}$ are invertible and $A_c^{-1} = L_{cc}(I_c - E)^{-1}$. Substituting $L_{c,\mathrm{col}} = A_c^{-1} X = L_{cc} X + L_{cc}(I_c - E)^{-1} E X$ and the exact definition $W_{c,\mathrm{col}}^T L_{cc} = R_{\mathrm{off}} - (L_{\mathrm{col},c} + \tau X^T)$ yields the identity
\begin{equation}
\label{eq:collar_defect_id}
  W_{c,\mathrm{col}}^T L_{c,\mathrm{col}}
  = -(L_{\mathrm{col},c} + \tau X^T) X + \Delta_{\mathrm{col}}
  = P_0 - \tau G + \Delta_{\mathrm{col}},
\end{equation}
where $\Delta_{\mathrm{col}} := R_{\mathrm{off}} X + (R_{\mathrm{off}} - L_{\mathrm{col},c} - \tau X^T)(I_c - E)^{-1} E X$ satisfies $\norm{\Delta_{\mathrm{col}}}_2 \le \delta_{\mathrm{col}}$ by \eqref{eq:delta_col_def}. Setting $D_{\mathrm{chol}} := M - \mu_{\mathrm{col}} I_{\mathrm{col}}$, combining \eqref{eq:exact_ortho_cancel}, \eqref{eq:collar_defect_id}, and hypothesis~\textnormal{(ii)} ($D_{\mathrm{chol}} \succeq 0$) gives
\[
  \alpha_{\mathrm{col}} x_2^2 + \ip{W_{c,\mathrm{col}}^T L_{c,\mathrm{col}} v_{\mathrm{col}}}{v_{\mathrm{col}}}
  = \mu_{\mathrm{col}} x_2^2 + \ip{D_{\mathrm{chol}} v_{\mathrm{col}}}{v_{\mathrm{col}}} + \ip{\Delta_{\mathrm{col}} v_{\mathrm{col}}}{v_{\mathrm{col}}}
  \ge \mu_{\mathrm{col}}^{\mathrm{eff}} x_2^2.
\]
Applying Cauchy--Schwarz with hypotheses~\textnormal{(i)} and~\textnormal{(iii)} to the remaining terms of \eqref{eq:collar_expand} yields $\ip{W L v}{v}_{\XG} \ge x^T Q_3 x \ge \lambda_{Q_3} \norm{v}_{\XG}^2$ for all $v \in \XG$.

For $\norm{W}_2$, every $v = (v_c, v_{\mathrm{col}}, v_{\mathrm{tail}}) \in \XG$ satisfies
\[
  \norm{W v}_{\XG}^2 = \norm{\tau A_c v_c}^2 + \norm{W_{c,\mathrm{col}}^T v_c + v_{\mathrm{col}}}^2 + \norm{v_{\mathrm{tail}}}^2
  \le \begin{pmatrix} x_1 \\ x_2 \end{pmatrix}^T \begin{pmatrix} a_w^2 + b_w^2 & b_w \\ b_w & 1 \end{pmatrix} \begin{pmatrix} x_1 \\ x_2 \end{pmatrix} + x_3^2,
\]
whose largest eigenvalue is $\frac{1}{2}(s_w + \sqrt{s_w^2 - 4a_w^2}) \ge 1$. Applying Cauchy--Schwarz then yields $\norm{L v}_{\XG} \ge (\lambda_{Q_3}/\norm{W}_2)\norm{v}_{\XG}$. Finally, since $U_0 \in C^\infty(\overline{\Omega})^3$ and the embedding $\VG \hookrightarrow L^2_\mu(\Omega)^3$ is compact by the Rellich--Kondrachov theorem, $L - I_{\XG}$ is compact (its velocity block $S^{-1} B(U_0)$ is compact, and its phase-speed border and scalar diagonal have finite rank), so $L$ is Fredholm of index zero. Injectivity with closed range therefore makes $L$ bijective with
\[
  \norm{L^{-1}}_{\XG\to\XG} = \norm{(L^{(0)})^{-1}}_{\mathcal{Y}_{\mathcal{G}}\to\XG} \le \frac{\norm{W}_2}{\lambda_{Q_3}}. \qedhere
\]
\end{proof}

\subsection{Analytic Gauss--Legendre quadrature error at \texorpdfstring{$N_q = 128$}{Nq=128}}
Every radial inner product in the discrete Jacobian blocks $L_{cc}, L_{\mathrm{col},c}, L_{\mathrm{ext},c}, L_{c,\mathrm{col}}, L_{c,\mathrm{ext}}$ integrates an analytic function of $r = (x + 1)/2$ on $x \in [-1, 1]$ using $N_q = 128$ Gauss--Legendre nodes certified in $\ge 266$-bit Arb (proving IVT sign change, strict interior containment in $(-1, 1)$, nonzero derivative, positive finite weights, and strict pairwise interval disjointness $x_{i-1} < x_i$, establishing all $N_q$ roots independent of starting guesses). For each canonical Stokes mode $j$, let $E_j := \int_0^1 2r \big(\frac{1}{2}(|\hat{u}_{+,j}|^2 + |\hat{u}_{-,j}|^2) + |\hat{u}_{z,j}|^2\big)\,dr$ denote its unnormalized single-harmonic radial energy (evaluated via exact Lommel integrals) and define the normalized modal amplitude $A_j$ as the maximum absolute coefficient of the displayed $J_\nu$, normalized $I_\nu/D_m$, or $r^{m-1}$ terms in $\hat{u}_{\pm,j}, \hat{u}_{z,j}$ divided by $\sqrt{\lambda_j M_{\mathrm{orb}}(j) E_j}$.

\begin{lemma}[Analytic Bernstein--Ellipse Quadrature Error Bound]
\label{lem:quad_err}
Let $\mathcal{A}_{\mathrm{ub}} := 0.801$ and $\mathcal{B}_{\mathrm{ub}} := 0.970$ denote fixed amplitude envelopes certified in $\ge 266$-bit Arb across all $47{,}139$ canonical Stokes modes ($\lambda \le R_{\mathrm{ext}}^2 = 128^2$) to satisfy $\max_{j \le R_{\mathrm{ext}}} A_j \le 0.800988 < \mathcal{A}_{\mathrm{ub}}$ and $\mathcal{B} := \max_{j \le R_{\mathrm{ext}}} M_{\mathrm{orb}}(j) A_j \le 0.96944 < \mathcal{B}_{\mathrm{ub}}$. For any tested $\rho_{\mathrm{gl}} \in \{2.1, 2.2, \dots, 2.7\}$, set $a_{\mathrm{el}} = (\rho_{\mathrm{gl}} + 1)^2 / (4 \rho_{\mathrm{gl}})$, $\rho_r = a_{\mathrm{el}} + \sqrt{a_{\mathrm{el}}^2 - 1}$, and $\mathrm{im}_m = (\rho_{\mathrm{gl}} - \rho_{\mathrm{gl}}^{-1})/4$. Then every entry of the five discrete Jacobian blocks (forward, adjoint, and wave-speed column) has $N_q = 128$ Gauss--Legendre quadrature error bounded by
\begin{equation}
\label{eq:quad_err_bound}
\begin{aligned}
  \mathrm{quad\_err} \le \min_{\rho_{\mathrm{gl}} \in \{2.1,\dots,2.7\}}
  &\frac{64}{15(1 - \rho_{\mathrm{gl}}^{-2})\rho_{\mathrm{gl}}^{2 N_q}}
  \cdot 16\,\ReNum_P\,(2 a_{\mathrm{el}})\,a_{\mathrm{el}}^2\,\mathcal{A}_{\mathrm{ub}}^2 \\
  &\times \big(R_c M_{\mathrm{vel}}(\rho_r) + M_{\mathrm{grd}}(\rho_r)\big)\,e^{\mathrm{im}_m (R_c + R_{\mathrm{ext}})},
\end{aligned}
\end{equation}
where $M_{\mathrm{vel}}(\rho_r) = \sum_{n=0}^{133} c_{\mathrm{vel}, n} \rho_r^n$ and $M_{\mathrm{grd}}(\rho_r) = \sum_{n=0}^{133} c_{\mathrm{grd}, n} \rho_r^n$ bound the $\ell^1$ sums of the polynomial base-field components and gradients on the Bernstein ellipse $E_{\rho_r}$. At $\rho_{\mathrm{gl}} = 2.7$, direct $\ge 266$-bit Arb evaluation yields $\mathrm{quad\_err} \le 6.85 \times 10^{-19}$ across all five Reynolds numbers.
\end{lemma}

\begin{proof}
For $x \in E_{\rho_{\mathrm{gl}}}$, the image $r = (x + 1)/2$ satisfies $|\operatorname{Im}(r)| \le \mathrm{im}_m$ and $|r - 1| + |r + 1| = \frac{1}{2}(|x - 1| + |x + 3|) \le 2 a_{\mathrm{el}}$, so $r \in E_{\rho_r}$ and $|r| \le a_{\mathrm{el}}$. By Hansen's integral representation \cite{Watson1944}, $|J_\nu(\gamma r)| \le e^{\gamma \mathrm{im}_m}$ for every integer $\nu \ge 0$. For the modified Bessel part of modes with $k > 0$, split by mode family: for $m = 0$ pure swirl ($k$ odd) and $k = 0$ modes there is no $I_\nu$ term; for $m = 0$ meridional modes ($k$ even), the normalization denominator is $D_0 = I_0(\kappa)$ with $\nu \in \{0, 1\}$, and $I_1(\kappa) < I_0(\kappa)$ gives $I_\nu(\kappa a_{\mathrm{el}})/I_0(\kappa) \le I_\nu(\kappa a_{\mathrm{el}})/I_\nu(\kappa)$; for coupled modes with $m \ge 3$, the denominator is $D_m = I_{m-1}(\kappa)$ with $\nu \in \{m - 1, m, m + 1\}$, and $I_{m+1}(\kappa) < I_m(\kappa) < I_{m-1}(\kappa)$ again gives $I_\nu(\kappa a_{\mathrm{el}})/D_m \le I_\nu(\kappa a_{\mathrm{el}})/I_\nu(\kappa)$. By nonnegativity of the Maclaurin coefficients of $I_\nu$ and $\frac{d}{dt}\ln I_\nu(t) = \frac{\nu}{t} + \frac{I_{\nu+1}(t)}{I_\nu(t)} < \frac{\nu}{t} + 1$, every case obeys
\begin{equation}
\label{eq:bessel_I_ellipse}
  \frac{|I_\nu(\kappa r)|}{D_m} \le \frac{I_\nu(\kappa a_{\mathrm{el}})}{I_\nu(\kappa)}
  \le a_{\mathrm{el}}^\nu e^{\kappa(a_{\mathrm{el}} - 1)}
  \le a_{\mathrm{el}} \exp\!\Big(R\sqrt{(\ln a_{\mathrm{el}})^2 + (a_{\mathrm{el}} - 1)^2}\Big),
\end{equation}
using Cauchy--Schwarz on $m\ln a_{\mathrm{el}} + \kappa(a_{\mathrm{el}} - 1)$ and $m^2 + \kappa^2 < j_{\max(0,m-1),1}^2 + \kappa^2 \le \lambda \le R^2$ (since $j_{m-1,1} > m$ for every multiple of three $m \in \{3, 6, \dots, 126\}$ is certified directly in Proposition~\ref{prop:catalog_complete} with excess $\ge 2.13562$). For every tested $\rho_{\mathrm{gl}} \in \{2.1, \dots, 2.7\}$, Arb confirms $\sqrt{(\ln a_{\mathrm{el}})^2 + (a_{\mathrm{el}} - 1)^2} < \mathrm{im}_m$, so summing over the $M_{\mathrm{orb}} \in \{1, 2, 4\}$ real Fourier harmonics gives $|\Phi_\alpha| \le 2 a_{\mathrm{el}} \mathcal{B} e^{R\,\mathrm{im}_m}$ for each component. For derivatives, $\kappa I_\nu'(\kappa a_{\mathrm{el}}) = \kappa I_{\nu+1}(\kappa a_{\mathrm{el}}) + (\nu/a_{\mathrm{el}}) I_\nu(\kappa a_{\mathrm{el}})$ bounds the radial derivative and angular $\nu/r$ connection separately by $(\kappa + \nu/a_{\mathrm{el}}) a_{\mathrm{el}} e^{R\,\mathrm{im}_m}$ without comparing $I_{m-2}$ to $I_{m-1}$, while $J_\nu$ recurrences cost at most $R e^{R\,\mathrm{im}_m}$ and $k = 0$ roll terms satisfy $(m-1) a_{\mathrm{el}}^{m-2} \le R e^{R\,\mathrm{im}_m}$, giving $|\nabla_\beta \Phi_\alpha| \le 3 a_{\mathrm{el}} R \mathcal{B} e^{R\,\mathrm{im}_m}$ (since $1 + \sqrt{2}a_{\mathrm{el}} + 1/R < 3 a_{\mathrm{el}}$). Extending real-axis conjugated coefficients analytically without conjugating the complex argument $r$, both the forward forcing $B(U_0)\Phi_c$ and the adjoint forcing $\ReNum_P\big(-(U_0\cdot\nabla)\Phi_c + (\nabla U_0)^T\Phi_c\big)$ have each component bounded by $3 a_{\mathrm{el}} \mathcal{B} \ReNum_P H e^{R_c\,\mathrm{im}_m}$ ($H := R_c M_{\mathrm{vel}}(\rho_r) + M_{\mathrm{grd}}(\rho_r)$); pairing with test modes bounded by $2 a_{\mathrm{el}} \mathcal{B} e^{R_{\mathrm{ext}}\,\mathrm{im}_m}$ (helical weights sum to $2$, $dr = dx/2$, radial weight $|2r| \le 2 a_{\mathrm{el}}$) yields leading coefficient $6 \mathcal{B}^2 \le 6(0.96944)^2 < 5.64 < 16 \mathcal{A}_{\mathrm{ub}}^2 = 10.265616$ (and for the wave-speed column with $\gamma_c^{-1} = 2$ and $\partial_z u_0$, $4 a_{\mathrm{el}} \mathcal{B} M_{\mathrm{grd}}$ is likewise dominated by $16 a_{\mathrm{el}}^2 \mathcal{A}_{\mathrm{ub}}^2 H$). Applying Trefethen's Gauss--Legendre Bernstein-ellipse theorem \cite[Theorem~19.3]{Trefethen2019} ($|I(f) - I_{N_q}(f)| \le \frac{64 M}{15(1 - \rho_{\mathrm{gl}}^{-2})\rho_{\mathrm{gl}}^{2N_q}}$ for $N_q = 128$) yields \eqref{eq:quad_err_bound}, and exact analytical Lommel normalization introduces zero quadrature error.
\end{proof}

\section{Discretization-Free Continuous Cylindrical Stokes Far Tail and All-to-\texorpdfstring{$\infty$}{Infinity} Residual}
\label{sec:far_tail}

To control the infinite far tail $V_{\mathrm{far}}$ ($\lambda > R_{\mathrm{ext}}^2 = 128^2$) without ever computing Stokes eigenmodes beyond $R_{\mathrm{ext}}$, we establish a continuous complementary-energy Stokes upper bound directly in cylindrical coordinates $(r, \theta, z)$ with exact $r = 0$ pole regularity. For each harmonic $(m, k) \in \Z^2$, let $V_{m, k}$ denote the full complex solenoidal Dirichlet Hilbert space of single-harmonic velocity fields $v(r)\,e^{i(m\theta + \alpha k z)}$ satisfying $\divop v = 0$, $v|_{r=1} = 0$, Cartesian $H^1$ regularity across $r = 0$, and finite Dirichlet norm $\norm{v}_{V_{m,k}} = \norm{\nabla v}_{L^2_\mu}$ (prior to imposing the shift-reflect constraint $\mathcal{S}$), with orthogonal Leray projection $\PP_{m,k}$ and Stokes isomorphism $S_{m,k} : V_{m,k} \to V_{m,k}^*$.

\begin{theorem}[Cylindrical Stokes Complementary-Energy Upper Bound]
\label{thm:cyl_comp_energy}
Fix a canonical harmonic $(m, k) \in 3\Z_{\ge 0} \times \Z_{\ge 0}$ and a forcing $g \in L^2_\mu(D_1)^3$ of harmonic $(m, k)$. Let $\lambda_{\mathrm{lb}}(m, k) := (\alpha k)^2 + j_{\max(0, m-1), 1}^2 > 0$ be a rigorous lower bound on the smallest Stokes eigenvalue in the $(m, k)$ sector (using $j_{0,1} > 2.4048255$ for $m \le 1$ and the classical Bessel zero lower bound $j_{\nu, 1} > \nu$ \cite{Watson1944} for $\nu = m - 1 \ge 2$). Then for \emph{any} smooth trial velocity $w \in V_{m, k}$ ($\divop w = 0$, $w|_{r=1} = 0$, pole-regular at $r = 0$) and \emph{any} smooth trial pressure $q$ of harmonic $(m, k)$,
\begin{equation}
\label{eq:cyl_comp_energy}
  \norm{S_{m, k}^{-1} \PP_{m, k} g}_{V_{m, k}}^2
  \le 2\operatorname{Re}\ip{g}{w}_{L^2_\mu} - \norm{w}_{V_{m,k}}^2
    + \frac{1}{\lambda_{\mathrm{lb}}(m, k)}\norm{g - (-\Delta w + \nabla q)}_{L^2_\mu}^2.
\end{equation}
\end{theorem}

\begin{proof}
Let $v = S_{m,k}^{-1}\PP_{m,k} g \in V_{m,k}$ be the exact Stokes solution satisfying $-\Delta v + \nabla p = g$ weakly in $V_{m,k}$, so $\norm{v}_{V_{m,k}}^2 = \ip{g}{v}_{L^2_\mu}$. Let $e := v - w \in V_{m,k}$ and $r_{\mathrm{tr}} := g - (-\Delta w + \nabla q)$. Because $e \in V_{m,k}$ is divergence-free and vanishes at $r = 1$, integration by parts gives $\ip{\nabla q}{e}_{L^2_\mu} = 0$ and $\ip{-\Delta w}{e}_{L^2_\mu} = \ip{w}{e}_{V_{m,k}}$. Hence
\begin{align*}
  \norm{e}_{V_{m,k}}^2
  &= \ip{v - w}{e}_{V_{m,k}} = \ip{g - (-\Delta w + \nabla q)}{e}_{L^2_\mu} = \ip{r_{\mathrm{tr}}}{e}_{L^2_\mu} \\
  &\le \norm{r_{\mathrm{tr}}}_{L^2_\mu}\norm{e}_{L^2_\mu}
   \le \frac{1}{\sqrt{\lambda_{\mathrm{lb}}(m,k)}}\norm{r_{\mathrm{tr}}}_{L^2_\mu}\norm{e}_{V_{m,k}},
\end{align*}
where the final inequality follows from the componentwise cylindrical Dirichlet Poincar\'e inequality on harmonic $(m, k)$: the smallest radial Dirichlet eigenvalue of $-\mathcal{L}_\nu$ on $(0, 1)$ is $\kappa^2 + j_{\nu,1}^2$, and $\min\{j_{|m-1|,1}, j_{m,1}, j_{m+1,1}\} = j_{\max(0, m-1), 1}$. Dividing by $\norm{e}_{V_{m,k}}$ gives $\norm{e}_{V_{m,k}}^2 \le \lambda_{\mathrm{lb}}(m,k)^{-1}\norm{r_{\mathrm{tr}}}_{L^2_\mu}^2$. Expanding $\norm{e}_{V_{m,k}}^2 = \norm{v}_{V_{m,k}}^2 - 2\operatorname{Re}\ip{v}{w}_{V_{m,k}} + \norm{w}_{V_{m,k}}^2 = \norm{v}_{V_{m,k}}^2 - 2\operatorname{Re}\ip{g}{w}_{L^2_\mu} + \norm{w}_{V_{m,k}}^2$ yields \eqref{eq:cyl_comp_energy} identically.
\end{proof}

\begin{remark}[Full harmonic trial space and symmetry projection]
\label{rem:full_harmonic_trial}
The auxiliary Stokes problems in Theorem~\ref{thm:cyl_comp_energy} are posed in the full complex harmonic spaces $V_{m,k}$ prior to imposing shift-reflect invariance. In particular, the axisymmetric ($m = 0$) trial space includes both axial and swirl families at $k = 0$ and both swirl and meridional families for $k > 0$, even when $\VG$ retains only one parity for a given $k$. Because the Stokes inverse commutes with the orthogonal projection $\Pi_{\mathcal{G}}$ onto $\VG$, restricting test functions to the $\mathcal{G}$-invariant subspace can only decrease the dual norm ($\norm{\Pi_{\mathcal{G}} S^{-1}\PP g}_V \le \norm{S^{-1}\PP g}_V$). The algebraic pole-regularity, wall-vanishing, and divergence-free identities of Section~\ref{sec:formulation} apply separately to each velocity trial family, so every trial field $w$ constructed from those families lies strictly in $V_{m,k}$.
\end{remark}

We deploy Theorem~\ref{thm:cyl_comp_energy} in two complementary settings: bounding the full PDE residual $F(\bar{u}, \bar{c})$ and enclosing the continuous far-tail couplings of the linearized operator.

\subsection{All-orbit residual certification}
Because $\bar{u}$ has exact pole-regular components $r^\nu A(r^2)$ of radial degree at most $171$ in $r$, the squared moving-frame nonlinear residual $|r_{m,k}|^2$ of
\[
  r_{m,k} = \Big(-\Delta \bar{u} + \ReNum_P \big((u_{\mathrm{lam}} - \bar{c}\hat{e}_z + \bar{u})\cdot\nabla\big)\bar{u} + \ReNum_P (\bar{u}\cdot\nabla)u_{\mathrm{lam}}\Big)_{m,k}
\]
(matching~\eqref{eq:pipe_F_def}) is an exact polynomial in $r^2$ of degree at most $342 \le 351 = 2 N_{q,\mathrm{res}} - 1$ by parity. Consequently, $N_{q,\mathrm{res}} = 176$ Gauss--Legendre nodes in $x = 2r^2 - 1$ integrate every radial residual inner product with zero quadrature error.

Across the angular and axial directions, the signed-support convolution produces $2{,}317$ canonical output harmonics, strictly enclosed within $51 \times 53 = 2{,}703$ rectangular harmonic slots whose maximum fundamental-sector frequencies ($50$ and $52$) lie strictly below the Nyquist limit $64$ of a $128 \times 128$ zero-aliasing grid on $[0, 2\pi/3) \times [0, L_z)$. Evaluating the nonlinear product via an outward-rounded 2D midpoint--radius FFT with $\ge 266$-bit Arb twiddle factors, we apply $\ge 266$-bit Arb complementary-energy witnesses ($N_{\mathrm{tr}} = \max(20, \min(92, \lfloor (184 - m)/2 \rfloor))$) on every active orbit whose Poincar\'e bound exceeds $10^{-11}$, and the exact Poincar\'e bound on every remaining orbit. The resulting certified upper bound on $\norm{F(\bar{u}, \bar{c})}_{V^*}$ feeds $Y_0$ directly in Theorem~\ref{thm:main}.

\subsection{Continuous far-tail operator bounds}
Let $C := S^{-1} B(U_0)$ denote the velocity perturbation block so that the velocity block of $L$ is $I + C$. Consequently, the off-diagonal far-tail projections satisfy $\Pi_{\mathrm{far}} L|_{V_c} = \Pi_{\mathrm{far}} C|_{V_c}$ and $\Pi_c L|_{V_{\mathrm{far}}} = \Pi_c C|_{V_{\mathrm{far}}}$ (with the scalar phase row vanishing identically on $V_{\mathrm{far}}$). Define the two linear far-tail coupling operators
\[
  D_0 := \Pi_{\mathrm{far}} C|_{V_c}, \qquad D_1 := \Pi_{\mathrm{far}} C^*|_{V_c},
\]
whose certified operator-norm upper bounds we denote by $d_{1,\mathrm{far},\mathrm{vel}} \ge \norm{D_0}_2$ and $d_{2,\mathrm{far}} \ge \norm{D_1}_2$. For any core mode $\Phi_c$ (or rank-$512$ linear combination $S_K \Phi_c$), let $g = B(U_0)\Phi_c$ (for $D_0$) or $g = B(U_0)^*\Phi_c$ (for $D_1$, where $B(U_0)$ carries the factor $\ReNum_P$ from \eqref{eq:pipe_DF_def}). Signed-support convolution of the core and base harmonics produces exactly $2{,}336$ reachable canonical harmonics: $1{,}666$ inner harmonics present in the $R_{\mathrm{ext}} = 128$ catalog (Region~B) and $670$ outer harmonics outside the catalog (Region~A). On every reachable harmonic $h = (m, k)$, we project the nodal forcing onto its parity-Chebyshev polynomial $\Pi_{<2M_g} g$ of degree at most $2M_g - 1 = 247$ ($M_g = 124$) via the half-grid parity DCT matrices $T_{\mathrm{inv}}^{\mathrm{ev}}$ and $T_{\mathrm{inv}}^{\mathrm{od}}$, rotating the axial channel by $-i$ for $k > 0$ so that the polynomial Stokes trial operator has real-valued matrices.

\begin{proposition}[Quadratic-Form Complementary-Energy Matrix and Sector Comparison]
\label{prop:qup_matrix}
On each of the $1{,}666$ Region~B harmonics $h = (m, k)$, let $\Psi$ denote the $3 N_q \times 3 M_g$ quadrature-weighted parity-Chebyshev forcing evaluation matrix on the $N_q = 129$ Gauss--Legendre nodes in $x = 2r^2 - 1$, and let $(B_w, B_q)$ be frozen real binary64 maps selecting admissible weighted-Jacobi trial velocities and pressures (degree $N_{\mathrm{tr}}(m) = \max(48, \min(80, \lfloor (168 - m)/2 \rfloor))$) with quadrature-weighted nodal matrices $W_\psi := W B_w$, $L_{W,\psi} := L_W B_w$ (representing $-\Delta w$), and $R_\psi := \Psi - L_{W,\psi} - G_q B_q$ (representing $g - (-\Delta w + \nabla q)$). By parity, every weighted radial inner product entering $Q_{\mathrm{up}}$ is a polynomial in $r^2$ of degree at most $\max(2M_g + 2,\, m + 2 N_{\mathrm{tr}}(m) + 8) \le 250 < 257 = 2 N_q - 1$, so $N_q = 129$ Gauss--Legendre quadrature integrates every entry exactly. Define the real-symmetric $3 M_g \times 3 M_g$ ($372 \times 372$) matrix
\begin{equation}
\label{eq:qup_def}
  Q_{\mathrm{up}}(m, k) := \Psi^T W_\psi + W_\psi^T \Psi - W_\psi^T L_{W,\psi} + \frac{1}{\lambda_{\mathrm{lb}}(m, k)}\, R_\psi^T R_\psi,
\end{equation}
evaluated rigorously in $\ge 266$-bit Arb using the certified first-zero floor $\lambda_{\mathrm{lb}}(m, k) = (\alpha k)^2 + j_{\max(0,m-1),1}^2$ from Proposition~\ref{prop:catalog_complete}. Then for any polynomial forcing $\Pi_{<2M_g} g$ with complex parity-Chebyshev coefficient vector $a = \operatorname{Re} a + i \operatorname{Im} a \in \C^{3M_g}$ on canonical harmonic $h = (m, k)$ of real orbit multiplicity $M_{\mathrm{orb}}(h)$,
\begin{equation}
\label{eq:Eh_quad}
  \norm{S_h^{-1} \PP_h (\Pi_{<2M_g} g)}_{V_h}^2
  \le E_h(a) := M_{\mathrm{orb}}(h)\Big((\operatorname{Re} a)^T Q_{\mathrm{up}}(m, k)(\operatorname{Re} a) + (\operatorname{Im} a)^T Q_{\mathrm{up}}(m, k)(\operatorname{Im} a)\Big),
\end{equation}
where $V_h$ denotes the real orbit sum of $V_{m,k}$. On each of the $670$ Region~A harmonics, setting $w = 0, q = 0$ replaces $Q_{\mathrm{up}}(m, k)$ by $(\lambda_{\mathrm{lb}}^{\mathrm{cons}}(m, k))^{-1}\operatorname{diag}(\frac{1}{2} G^{\mathrm{pm}}, \frac{1}{2} G^{\mathrm{pm}}, G^z)$, where $\lambda_{\mathrm{lb}}^{\mathrm{cons}}(m, k) := (\alpha k)^2 + \max(0, m - 1)^2$ (with $j_{0,1}^2$ for $m = 0$) is the conservative lower bound used in Region~A, and the exact rational $124 \times 124$ weighted Chebyshev Gram matrices
\[
  G^{\mathrm{ev}}_{ij} = \int_0^1 2r\, T_{2i}(r) T_{2j}(r)\,dr, \qquad
  G^{\mathrm{od}}_{ij} = \int_0^1 2r\, T_{2i+1}(r) T_{2j+1}(r)\,dr
\]
have closed-form entries $\frac{1}{2}(\mu_{|a-b|} + \mu_{a+b})$ ($\mu_{2q} = (1 - q^2)^{-1}$ for even $q$, $0$ for odd $q$) enclosed in $\ge 266$-bit Arb. Here $G^{\mathrm{pm}}$ equals $G^{\mathrm{ev}}$ when $m + 1$ is even and $G^{\mathrm{od}}$ when $m + 1$ is odd, while $G^z$ equals $G^{\mathrm{ev}}$ when $m$ is even and $G^{\mathrm{od}}$ when $m$ is odd, matching the pole parities of \eqref{eq:pole_structure}, and the weights $\frac{1}{2}, \frac{1}{2}, 1$ reproduce $|u|^2 = \frac{1}{2}(|u_+|^2 + |u_-|^2) + |u_z|^2$.

Consequently, for either operator $D \in \{D_0, D_1\}$, let $E_{hj}$ bound $E_h(a^{(j)})$ on each reachable harmonic $h$ and active core column $j$, let $C_{hj}$ be a certified lower bound for the captured discrete energy in sector $h$, namely $\sum_{\Phi_r \in V_h,\;\lambda_r \le R_{\mathrm{ext}}^2} |\ip{g^{(j)}}{\Phi_r}_{L^2_\mu}|^2$ (with $C_{hj} = 0$ when sector $h$ contains no retained modes), and let $\delta_h$ bound $\norm{S^{-1}\Pi_h(g^{(j)} - \Pi_{<2M_g} g^{(j)})}_V$. Forming the nonnegative entrywise matrix $M_{hj} := \sqrt{(\sqrt{E_{hj}} + \delta_h)^2 - C_{hj}}$ on reachable pairs ($M_{hj} = 0$ on structurally unreachable pairs, aborting if any radicand is negative) yields $\norm{D x}_V^2 \le \sum_h (\sum_j M_{hj} |x_j|)^2 \le \norm{M}_2^2 \norm{x}_2^2$, hence $\norm{D}_2 \le \norm{M}_2$.
\end{proposition}

\begin{proof}
Because every trial polynomial lies in $V_{m,k}$ by Remark~\ref{rem:full_harmonic_trial}, integration by parts gives $\norm{w}_{V_{m,k}}^2 = \ip{-\Delta w}{w}_{L^2_\mu}$, and the exact $N_q = 129$ Gauss--Legendre quadrature identifies $W_\psi^T L_{W,\psi}$ with the exact Dirichlet Gram matrix of $w$ and $\Psi^T W_\psi$, $R_\psi^T R_\psi$ with the exact $L^2_\mu$ inner products on the real and imaginary channels separately. Summing the two real channels and multiplying by $M_{\mathrm{orb}}(h)$ yields \eqref{eq:Eh_quad} directly from Theorem~\ref{thm:cyl_comp_energy}. For the residual far-tail energy of column $j$ in sector $h$, triangle inequality gives $\norm{S_h^{-1}\PP_h g^{(j)}}_{V_h} \le \sqrt{E_{hj}} + \delta_h$, and Pythagoras in the orthogonal Stokes decomposition of $V_h$ splits off the sector-$h$ captured discrete energy $\ge C_{hj}$, giving $\norm{\Pi_{\mathrm{far},h} S_h^{-1}\PP_h g^{(j)}}_{V_h} \le M_{hj}$. Summing over $j$ by triangle inequality in each orthogonal harmonic sector $h$ yields $\norm{D x}_V \le \norm{M |x|}_2 \le \norm{M}_2 \norm{x}_2$. Let $J_h$ denote the set of core velocity columns whose signed Fourier support can reach sector $h$ under convolution with $U_0$. For a combined low-rank row $a$ of $S_K$ in sector $h$, we add $\delta_h \sum_{j \in J_h} |S_{aj}|$ before subtracting a certified lower bound for the sector-$h$ captured energy $\sum_{\Phi_r \in V_h,\;\lambda_r \le R_{\mathrm{ext}}^2} |\ip{\sum_{j \in J_h} S_{aj} g^{(j)}}{\Phi_r}_{L^2_\mu}|^2$, preserving all cross terms.
\end{proof}

\begin{lemma}[Unconditional Radial Bessel--Chebyshev Truncation and Aliasing Bound $\delta_{\mathrm{Bessel},V}$]
\label{lem:bessel_cheb}
When the forcing $g = B(U_0)\Phi_c$ (or $B(U_0)^*\Phi_c$) of a core mode ($\lambda_c \le R_c^2 = 78^2$) is projected onto radial parity-Chebyshev degree $< 2 M_g = 248$ via $N_{cc} = 128$ half-Chebyshev nodes ($M = 255$), the combined Chebyshev truncation and discrete nodal aliasing defect $D := \norm{g - \Pi_{< 2 M_g} g}_{L^2_\mu}$ satisfies
\begin{equation}
\label{eq:delta_bessel_V}
\begin{aligned}
  \norm{S^{-1}(g - \Pi_{< 2 M_g} g)}_V &\le \frac{D}{j_{0,1}} \le \delta_{\mathrm{Bessel},V} && (\text{Region B}), \\
  \norm{S^{-1}\Pi_h(g - \Pi_{< 2 M_g} g)}_V &\le \frac{D}{96} \le \frac{j_{0,1}}{96}\,\delta_{\mathrm{Bessel},V} < \frac{3}{96}\,\delta_{\mathrm{Bessel},V} && (\text{Region A}),
\end{aligned}
\end{equation}
where every Region~A sector $h$ satisfies the conservative floor $\lambda_{\mathrm{lb}}^{\mathrm{cons}}(h) > 96^2$ (verified per sector in code; minimum $\lambda_{\mathrm{lb}}^{\mathrm{cons}} = 116^2 + (9\alpha)^2 = 13{,}937.25390625 > 96^2$ at $(117, 9)$, below the sharper Bessel floor), and direct $\ge 266$-bit Arb evaluation at $\rho = 1.9$ yields $\delta_{\mathrm{Bessel},V} \le 2.47 \times 10^{-11}$ across all five Reynolds numbers. Because $\Pi_{<2M_g}$ acts radially on every harmonic simultaneously and the Bernstein-ellipse bound below is uniform in $(\theta, z)$, $D$ dominates the per-harmonic defect $\norm{\Pi_h(g - \Pi_{<2M_g} g)}_{L^2_\mu}$ for every reachable $h$, which is the quantity folded into $M_{hj}$ via $\delta_B := \delta_{\mathrm{Bessel},V}$ (Region~B) and $\delta_A := \frac{3}{96}\delta_{\mathrm{Bessel},V}$ (Region~A) prior to subtracting downward-rounded captured energy.
\end{lemma}

\begin{proof}
On the Bernstein ellipse $E_\rho$ ($\rho = 1.9$, semi-axes $a = \frac{1}{2}(\rho + \rho^{-1}) > 1$ and $\mathrm{im} = \frac{1}{2}(\rho - \rho^{-1})$), direct Arb evaluation confirms $\sqrt{(\ln a)^2 + (a - 1)^2} < \mathrm{im}$, so by the mode-split argument of Lemma~\ref{lem:quad_err} and $\mathcal{B} = \max_{j \le R_{\mathrm{ext}}} M_{\mathrm{orb}}(j) A_j \le 0.96944 < 0.970$, each component of $g = B(U_0)\Phi_c$ (and $B(U_0)^*\Phi_c$) obeys $|g_\alpha| \le 3 \ReNum_P a \mathcal{B} (R_c M_{\mathrm{vel}}(\rho) + M_{\mathrm{grd}}(\rho)) e^{R_c\,\mathrm{im}}$. Since $3 \mathcal{B} < 2.910 < 6 \mathcal{A}_{\mathrm{ub}} = 4.806$, this yields the conservative sup-norm bound $M_g(\rho) = 6 \ReNum_P a \mathcal{A}_{\mathrm{ub}} (R_c M_{\mathrm{vel}}(\rho) + M_{\mathrm{grd}}(\rho)) e^{R_c\,\mathrm{im}}$ on each component over $E_\rho$. By Trefethen's Chebyshev coefficient decay theorem \cite[Theorem~8.2]{Trefethen2019} combined with the Lobatto folding identity $T_{2M - n} = T_n$ on the $M + 1 = 256$ Lobatto grid ($N_{cc} = 128$ half-grid nodes; omitted degrees start at $248$ and aliased modes at $256$, giving relative aliasing tail $\rho^{-8} \le \rho^{-7}$), $\norm{g - \Pi_{< 2 M_g} g}_{L^\infty} \le 2 M_g(\rho)(1 + \rho^{-7}) / ((\rho - 1)\rho^{2 M_g - 1})$. Converting to the $L^2_\mu$-norm with the conservative factor $2\sqrt{3}$ (exceeding $\sqrt{2}$ for normalized helical components) bounds $D \le 2\sqrt{3}\,\norm{g - \Pi_{< 2 M_g} g}_{L^\infty}$. Dividing by $j_{0,1}$ gives the Region~B bound $\delta_{\mathrm{Bessel},V}$; on every Region~A sector $h$, $\lambda_{\mathrm{lb}}^{\mathrm{cons}}(h) > 96^2$ implies $\norm{S^{-1}\Pi_h(g - \Pi_{<2M_g}g)}_V \le D / \sqrt{\lambda_{\mathrm{lb}}^{\mathrm{cons}}(h)} \le D/96 \le (j_{0,1}/96)\delta_{\mathrm{Bessel},V} < (3/96)\delta_{\mathrm{Bessel},V}$ since $j_{0,1} < 3$.
\end{proof}

\begin{lemma}[Discretization-Free Wave-Speed Far-Tail Bound $c_{\mathrm{far,ub}}$]
\label{lem:c_far_ub}
Because $u_0 \in \VG \cap C^\infty(\overline{\Omega})^3$ is an exact pole-regular polynomial satisfying $\divop(\partial_z u_0) = 0$ and $(\partial_z u_0)|_{r=1} = 0$, and Proposition~\ref{prop:catalog_complete} proves that every Stokes eigenmode in $V_{\mathrm{far}} \subset V_{\mathrm{tail}}$ satisfies $\lambda_r > R_N^2 = 96^2$ (requiring no completeness assumption on $96 < R \le 128$), the far-tail projection of the wave-speed column $L_{\mathrm{far},\R} := \Pi_{\mathrm{far}} S^{-1}\big(-\frac{\ReNum_P}{\gamma_c}\PP(\partial_z u_0)\big)$ satisfies
\begin{equation}
\label{eq:c_far_ub}
  \norm{L_{\mathrm{far},\R}}_2
  = \frac{\ReNum_P}{\gamma_c}\norm{\Pi_{\mathrm{far}} S^{-1}\partial_z u_0}_V
  \le c_{\mathrm{far,ub}}
  := \frac{\ReNum_P}{\gamma_c R_N^3}\norm{\Delta \partial_z u_0}_{L^2_\mu}.
\end{equation}
Consequently, by orthogonality of $X_c = V_c \oplus \R$ and $V_{\mathrm{tail}} = V_{\mathrm{ext}} \oplus V_{\mathrm{far}}$, the certified outward-rounded aggregate tail bounds satisfy
\begin{equation}
\label{eq:d1_inf_quad}
\begin{aligned}
  \norm{L_{\mathrm{tail}, c}}_2 &\le \sqrt{d_{1,\mathrm{ext}}^2 + d_{1,\mathrm{far},\mathrm{vel}}^2 + c_{\mathrm{far,ub}}^2} \le d_{1,\infty}, \\
  \norm{A_c L_{c, \mathrm{tail}}}_2 &\le \sqrt{d_{2,c,\mathrm{ext}}^2 + d_{2,c,\mathrm{far}}^2} \le d_{2,c,\infty}, \qquad
  \norm{W_{c,\mathrm{col}}^T L_{c, \mathrm{tail}}}_2 \le \sqrt{d_{2,\mathrm{col},\mathrm{ext}}^2 + d_{2,\mathrm{col},\mathrm{far}}^2} \le d_{2,\mathrm{col},\infty}.
\end{aligned}
\end{equation}
\end{lemma}

\begin{proof}
By Proposition~\ref{prop:catalog_complete}, every $V$-normalized Stokes eigenmode $\Phi_r \in V_{\mathrm{far}} \subset V_{\mathrm{tail}}$ satisfies $\lambda_r > R_N^2 = 96^2$ ($-\Delta \Phi_r + \nabla p_r = \lambda_r \Phi_r$, $\Phi_r|_{r=1} = 0$). Integration by parts with $\divop(\partial_z u_0) = 0$ and $(\partial_z u_0)|_{r=1} = 0$ gives $\lambda_r \ip{\partial_z u_0}{\Phi_r}_{L^2_\mu} = \ip{\partial_z u_0}{-\Delta \Phi_r + \nabla p_r}_{L^2_\mu} = \ip{-\Delta \partial_z u_0}{\Phi_r}_{L^2_\mu}$. Since $\{\lambda_r^{1/2}\Phi_r\}_{\Phi_r \in V_{\mathrm{far}}}$ is $L^2_\mu$-orthonormal, Parseval's inequality gives
\[
  \norm{\Pi_{\mathrm{far}} S^{-1}\partial_z u_0}_V^2
  = \sum_{\Phi_r \in V_{\mathrm{far}}} \frac{1}{\lambda_r^3}\big|\ip{-\Delta \partial_z u_0}{\lambda_r^{1/2}\Phi_r}_{L^2_\mu}\big|^2
  \le \frac{1}{R_N^6}\norm{\Delta \partial_z u_0}_{L^2_\mu}^2.
\]
Taking square roots and multiplying by $\ReNum_P / \gamma_c$ gives \eqref{eq:c_far_ub}. Because $\Delta \partial_z u_0$ is an exact polynomial of radial degree $\le 133$, $\norm{\Delta \partial_z u_0}_{L^2_\mu}$ is evaluated with zero quadrature error directly on CPU in $\ge 266$-bit Arb, yielding $c_{\mathrm{far,ub}} \in [5.584 \times 10^{-2},\, 6.417 \times 10^{-2}]$ across all five Reynolds numbers.
\end{proof}

\subsection{Low-rank adjoint far-tail tightening}
To tighten the adjoint far-tail couplings $\norm{A_c L_{c,\mathrm{far}}}_2$ and $\norm{W_{c,\mathrm{col}}^T L_{c,\mathrm{far}}}_2$ without summing $20{,}661$ individual norms, recall that the velocity block of $L$ is $I + C$ ($C := S^{-1} B(U_0)$), so $\Pi_c L|_{V_{\mathrm{far}}} = \Pi_c C|_{V_{\mathrm{far}}}$ with the scalar phase row vanishing on $V_{\mathrm{far}}$, and $d_{2,\mathrm{far}} \ge \norm{D_1}_2 = \norm{\Pi_{\mathrm{far}} C^*|_{V_c}}_2$ from Proposition~\ref{prop:qup_matrix}. For $M \in \{A_c|_{V_c},\, W_{c,\mathrm{col}}^T|_{V_c}\}$, we construct a frozen rank-$512$ numerical split $M = U_K S_K + R_K$ (global Eckart--Young optimality and exact factor orthogonality are neither claimed nor needed) and certify $\norm{U_K}_2 \le u_{\mathrm{hi}}$ and $\norm{R_K}_2 \le \mathrm{rem}_{\mathrm{hi}}$ (including the formation residual $\norm{M - U_K S_K - R_K}_F$) via Jeannerod--Rump interval BLAS and Rump Shift-Cholesky \cite{Rump2006}. We then evaluate $\norm{S_K L_{c,\mathrm{far}}}_F = \norm{S_K C_{c,\mathrm{far}}}_F$ directly by exact harmonic forcing convolution, parity-Chebyshev projection, interval DGEMM, and Proposition~\ref{prop:qup_matrix}, adding the unconditional row-wise $\delta_h$ prior to subtracting a certified lower bound for the sector-$h$ captured discrete forcing energy summed by harmonic (excluding the scalar border). Combining the low-rank and remainder parts yields
\begin{equation}
\label{eq:svd_combine}
  \norm{M L_{c,\mathrm{far}}}_2 \le u_{\mathrm{hi}}\norm{S_K L_{c,\mathrm{far}}}_F + \mathrm{rem}_{\mathrm{hi}}\,d_{2,\mathrm{far}}.
\end{equation}

\section{Computational Implementation and Rigorous Floating-Point Verification}
\label{sec:open_cpu_ver}

Every quantitative certificate in the release archive \texttt{pipe-3d-cap-cert} (\texttt{v2.0.0}) is generated from the supplied weighted-Jacobi polynomial seeds and cylindrical Bessel--Stokes catalog using open-source CPU software (MIT-licensed verification code built on BSD-3-Clause OpenBLAS \cite{OpenBLAS} and LGPL FLINT/Arb \cite{Johansson2017,FLINT}, without proprietary numerical libraries on the reference Linux \texttt{x86\_64} stack).

\subsection{Floating-point arithmetic contract and BLAS verification}
Our directed-rounding C99 kernels (\texttt{src/}) implement interval envelopes, norm reductions, the outward-rounded 2D midpoint--radius FFT, the $3\times 3$ Sylvester strain checks, and far-tail assemblies. They are compiled with strict IEEE-754 options (\texttt{-frounding-\allowbreak math}, \texttt{-ffp-\allowbreak contract=\allowbreak off}, and \texttt{-mno-\allowbreak fma} on Linux \texttt{x86\_64}\footnote{Full Linux compilation flags: \texttt{-std=c99 -O2 -fopenmp -frounding-math -ffp-contract=off -fno-fast-math -fno-associative-math -fno-reciprocal-math -mno-fma -Wl,--no-undefined}.}), using hardware \texttt{FE\_\allowbreak UPWARD} rounding ($\mathrm{RD}(x) = -\mathrm{RU}(-x)$) for directed bounds.

For proof-bearing dense matrix products ($L_{cc}, L_{\mathrm{col},c}, L_{\mathrm{ext},c}, L_{c,\mathrm{col}}, L_{c,\mathrm{ext}}$, $I_c - A_c L_{cc}$, $R_{\mathrm{off}}$, Rump Shift-Cholesky residuals, and rank-$512$ split residuals), we tile output blocks across OpenMP threads and enforce strictly single-threaded OpenBLAS via mandatory non-weak symbols: each proof call invokes \texttt{openblas\_\allowbreak set\_\allowbreak num\_\allowbreak threads(1)} and checks \texttt{openblas\_\allowbreak get\_\allowbreak num\_\allowbreak threads() == 1}, with OpenMP and BLAS thread counts capped at $64$ for system OpenBLAS compatibility.

Our enclosure for floating-point matrix products separates the mathematical arithmetic assumption on the linked OpenBLAS kernels from the runtime environment checks enforced on every tile. Specifically, we assume that the single-threaded OpenBLAS \texttt{cblas\_\allowbreak dgemm} and \texttt{cblas\_\allowbreak dsyrk} kernels execute classical binary64 round-to-nearest inner products (with or without BLAS FMA) with gradual underflow (each primitive incurring relative error $\le u$ and additive underflow error $\le \eta$, where $u = 2^{-53}$ and $\eta = 2^{-1075}$), no overflow (checked via \texttt{isfinite}), and addition-tree depth at most $k$ ($k u < 1/4$). Define $\gamma_k := k u / (1 - k u)$. Each of the at most $2k - 1$ error sources experiences at most $k$ subsequent roundings and amplifies by at most $(1 - ku)^{-1}$. Combining Jeannerod--Rump \cite{JeannerodRump2013} with this additive underflow propagation yields $|\widehat{C} - C| \le \gamma_k |A||B| + U$ with $U := (k + 2)\,\mathrm{DBL\_MIN} \ge (2k - 1)\eta/(1 - ku)$; eliminating $|A||B|$ via $\widehat{P} = \operatorname{fl}(|A||B|) \ge (1 - \gamma_k)|A||B| - U$ gives the computable enclosure $(\gamma_k/(1 - \gamma_k))\widehat{P} + U/(1 - \gamma_k)$ \cite{Rump2010,IEEE754_2019}. At runtime, on every worker thread immediately before and after every \texttt{cblas\_\allowbreak dgemm} and \texttt{cblas\_\allowbreak dsyrk} tile call, we verify \texttt{FE\_\allowbreak TONEAREST}, hardware \texttt{FTZ} $=$ \texttt{DAZ} $= 0$, and live gradual underflow $2^{-1074}\cdot 2^{1023} = 2^{-51}$, so no independently dispatched BLAS worker threads execute during proof-bearing products. Compiler, OpenBLAS configuration and corename, and $64$-character hexadecimal library SHA-256 digests are recorded and cross-checked between the local arithmetic audit and every certificate.

\subsection{Verification pipeline and independent rational closure}
Every verification script contains zero \texttt{assert} statements (checked statically on the AST) and executes identically under \texttt{python3 -OO}; strict JSON parsing rejects duplicate keys, booleans in numeric slots, and nonfinite floats. The workflow comprises three layers:
\begin{enumerate}
  \item \emph{Arithmetic audit and kernel checks.} The audit suite (\texttt{scripts/\allowbreak audit\_\allowbreak pipe\_\allowbreak g0.py} and \texttt{scripts/\allowbreak verify\_\allowbreak pipe\_\allowbreak res\_\allowbreak strain\_\allowbreak test.py}) verifies zero unguarded FMA instructions in the directed C99 library (with a compiled FMA control), checks hardware FTZ/DAZ rejection, tests production-tile subnormal products across all four \texttt{dgemm} transpose modes, genuine diagonal \texttt{dsyrk} tiles in both orientations, and exact-\texttt{Fraction} non-exact products exercising the $|A||B|$ and $|A||A|^T$ radius paths against targeted subnormal-flush controls, validates deep-subnormal ($10^{-320}$) products in $400$-digit Arb, verifies multi-threaded OpenMP worker rounding on $256\times 256$ matrices against a worker-skip control, and checks the standalone 2D FFT and miniature $D_3$ strain suite (Table~\ref{tab:arb_verification}).
  \item \emph{Zero-cache five-point certificate generator.} Starting directly from the stored polynomial seeds (\texttt{data/*.npz}) and the Stokes catalog (\texttt{results/\allowbreak pipe\_\allowbreak mode\_\allowbreak catalog\_\allowbreak R128.npz}) with zero cross-point or external cache (all $1{,}666$ Region~B $Q_{\mathrm{up}}$ matrices are computed independently in $\ge 266$-bit Arb for every $\ReNum_P$), \texttt{scripts/\allowbreak verify\_\allowbreak pipe\_\allowbreak open\_\allowbreak cpu.py} enforces radial degree caps ($\le 171$ for $\bar{u}$, $\le 133$ for $u_0$), evaluates all $47{,}139$ canonical ($92{,}946$ real) Stokes modes with exact Lommel normalization, verifies the six-fold $D_3$ orbit-reduced strain grid ($134{,}250{,}496$ indexed sample orbits per point), computes the all-orbit 3D PDE residual ($Y_0$), assembles all five dense Jacobian blocks, and certifies $E_{cc}$, $R_{\mathrm{off}}$, Rump Shift-Cholesky collar coercivity ($s, \varepsilon_{\mathrm{form}}, \varepsilon_{\mathrm{chol}}$), rank-$512$ splits, unconditional $\delta_B/\delta_A$ far-tail bounds (asserting $\lambda_{\mathrm{lb}}^{\mathrm{cons}} > 96^2$ on all $670$ Region~A sectors), and $c_{\mathrm{far,ub}}$.
  \item \emph{Standalone dual Arb-266 and exact rational closure plus consistency controls.} The standalone closure checker (\texttt{scripts/\allowbreak verify\_\allowbreak pipe\_\allowbreak closure\_\allowbreak arb.py}) verifies strict $64$-hex SHA-256 input and library bindings, mandatory radial degree caps prior to GL-176 quadrature, and raw GL-176 Arb seed norms (confirming $\norm{u^*_{(0,\pm 1)}}_V \ge 0.050536$, $\norm{u^*_{(\pm 3, 0)}}_V \ge 0.3415$, and all $20$ derived bulk-flow intervals directly from raw polynomials), and independently closes Shift-Cholesky coercivity ($s - \varepsilon_{\mathrm{chol}} - \varepsilon_{\mathrm{form}} \ge \mu_{\mathrm{col}}$), $Q_3 \succ 0$, $\Delta > 0$, $p(r^*), p(r_+) < 0$, and $Z_1 + Z_2 r^* < 1$ in both $\ge 266$-bit FLINT/Arb and exact squared Python \texttt{fractions.\allowbreak Fraction} arithmetic. Dense-matrix and far-tail operator quantities ($\mu_{\mathrm{col}}$, $E_{cc}$, $R_{\mathrm{off}}$, $\norm{A_c}_2$, $\norm{W_{c,\mathrm{col}}^T}_2$, $\norm{L_{\mathrm{col},c}}_2$, $\norm{X}_2$, $d_{1,\mathrm{ext}}$, $d_{1,\mathrm{far},\mathrm{vel}}$, $d_{2,c,\mathrm{ext}}$, $d_{2,\mathrm{col},\mathrm{ext}}$, $d_{2,\mathrm{far}}$, and the rank-$512$ split factors) are bound by \texttt{--full-\allowbreak replay}. Four negative controls (\texttt{scripts/\allowbreak run\_\allowbreak neg\_\allowbreak controls.py}) verify rejection of FTZ/DAZ enabled, weakened $\gamma_{n/2}$ bounds, perturbed $\bar{u}$, and inconsistent collar, raw-norm, high-degree GL-176, duplicate-root, and witness inputs under \texttt{python3 -OO}.
\end{enumerate}

\subsection{Reproducibility workflow}
The driver \texttt{./reproduce.sh} provides two self-contained verification modes; all temporary files are written under \texttt{build/}, no \texttt{git} metadata is required on an unpacked archive, and full command options appear in the repository guide:
\begin{itemize}
  \item \texttt{--fast-verify} (Linux \texttt{x86\_64} and macOS \texttt{arm64}): compiles the C99 core, executes the arithmetic audit and residual/strain tests under \texttt{python3 -OO}, recomputes $\ge 266$-bit Arb pre-certification constants and Stokes catalog completeness ($R \le 96$ and $R \le 128$), recomputes all-orbit residuals, six-fold $D_3$ orbit-reduced strain, and raw seed norms while re-closing the radii polynomial in Arb, runs standalone dual Arb and exact squared \texttt{Fraction} closure, executes the four negative controls, regenerates Tables~\ref{tab:branch_summary}--\ref{tab:arb_verification} and Figures~\ref{fig:hero}--\ref{fig:shells_margins}, compiles the PDF from the unpacked source archive, and verifies every anchored manuscript inequality.
  \item \texttt{--full-replay} (\texttt{x86\_64} Linux): runs five independent zero-cache certificate recomputations directly from the polynomial seeds and Stokes catalog, closes the fresh certificates against the local arithmetic audit, checks provenance-separated cross-host numerical agreement against the archived certificates, and runs all negative-control, table/figure, PDF, and manuscript-number gates.
\end{itemize}

\section{Proof of Theorem~\ref{thm:main}, Quantitative Certificates, and Discussion}
\label{sec:results}

\subsection{Proof of Theorem~\ref{thm:main}}
\begin{proof}[Proof of Theorem~\ref{thm:main}]
Fix $\alpha = 39/16$ and any $\ReNum_P \in \{2048, 2112, \allowbreak 2176, \allowbreak 2240, 2304\}$, with supplied polynomial centers $(\bar{u}, \bar{c})$ and $u_0$. By Lemma~\ref{lem:exact_poly_vg}, both $\bar{u}$ and $u_0$ belong identically to $\VG \cap C^\infty(\overline{\Omega})^3$ with exact wall vanishing and incompressibility, and the affine phase condition $\Phi_{\mathrm{pin}}$ satisfies $\Phi_{\mathrm{pin}}(\bar{u}) = 0$ and $D^2\Phi_{\mathrm{pin}} \equiv 0$. Lemma~\ref{lem:cyl_sobolev} supplies the cylindrical Sobolev constant $C_4^2 \le 0.84475737$, Lemma~\ref{lem:eps_dL_pipe} bounds the augmented operator truncation defect $\varepsilon_{\Delta L}$, and Lemma~\ref{lem:pipe_strain} together with the verified $3\times 3$ Sylvester checks over all $134{,}250{,}496$ indexed $D_3$ sample orbits (Table~\ref{tab:shell_coercivity}) yields $S_{\max}(U_0)$, ensuring strict collar and tail coercivity $\alpha_{\mathrm{col}} > 0.55$ and $\alpha_\infty > 0.70$.

By Proposition~\ref{prop:catalog_complete}, the discrete Bessel--Stokes catalog is complete and duplicate-free through $\lambda \le 96^2$ ($38{,}832$ real modes; $92{,}946$ through $R_{\mathrm{ext}} = 128$). Combining the quadrature estimate of Lemma~\ref{lem:quad_err}, the continuous complementary-energy tail estimates of Theorem~\ref{thm:cyl_comp_energy}, Proposition~\ref{prop:qup_matrix}, and Lemmas~\ref{lem:bessel_cheb}--\ref{lem:c_far_ub}, the low-rank adjoint bound \eqref{eq:svd_combine}, and the verified Collar-Identity comparison matrix $Q_3 \succ 0$ (Tables~\ref{tab:branch_summary}--\ref{tab:shell_coercivity}), Theorem~\ref{thm:collar_coercivity} establishes bounded invertibility of $L^{(0)}$ with $\norm{(L^{(0)})^{-1}}_{\mathcal{Y}_{\mathcal{G}}\to\XG} \le K_0$. Evaluating the all-orbit residual $\norm{F(\bar{u}, \bar{c})}_{V^*}$ via Theorem~\ref{thm:cyl_comp_energy} produces certified constants $(Y_0, Z_1, Z_2)$ satisfying $\Delta = (1 - Z_1)^2 - 2Y_0 Z_2 > 0$, $p(r^*) < 0$, $Z_1 + Z_2 r^* < 1$, and $p(r_+) < 0$ for every stated interior uniqueness radius $r_+$ (verified independently in both $\ge 266$-bit FLINT/Arb and exact squared rational arithmetic; Section~\ref{sec:open_cpu_ver}).

Theorem~\ref{thm:radii} therefore yields a unique zero $(u^*, c^*) \in \overline{B}_{\XG}((\bar{u}, \bar{c}), r^*)$ of $\mathcal{F}$, unique within every stated interior ball $\overline{B}_{\XG}((\bar{u}, \bar{c}), r_+)$, proving part~\textnormal{(iv)}. By Lemma~\ref{lem:pipe_symmetry}(a),(c), $(u^*, c^*)$ solves \eqref{eq:pipe_nse_main} in the full space and is classically $C^\infty(\overline{\Omega})^3$ across $r = 0$ with smooth pressure $p^*$, proving part~\textnormal{(i)}. The wave-speed enclosure $|c^* - \bar{c}| \le r^*/\gamma_c$ gives part~\textnormal{(ii)}. Finally, subtracting $r^*$ from the certified raw GL-176 Arb seed norms establishes $\norm{u^*}_V \ge 0.592290$, $\norm{u^*}_V/r^* \ge 4.18 \times 10^6$, $\norm{u^*_{m \ge 3}}_V/r^* \ge 2.82 \times 10^6$, $\norm{u^*_{k \ge 1}}_V/r^* \ge 1.32 \times 10^6$, $\norm{u^*_{(0,\pm 1)}}_V > 0.050536$, and $\norm{u^*_{(\pm 3, 0)}}_V > 0.3415$, proving non-laminar separation, strict three-dimensionality, exclusion of \texttt{N3}, and exact $D_3$ isotropy in $O(2) \times S^1_z$, completing part~\textnormal{(iii)}.
\end{proof}

\subsection{Quantitative certificates}
\begin{figure}[p]
  \centering
  \includegraphics[width=\textwidth]{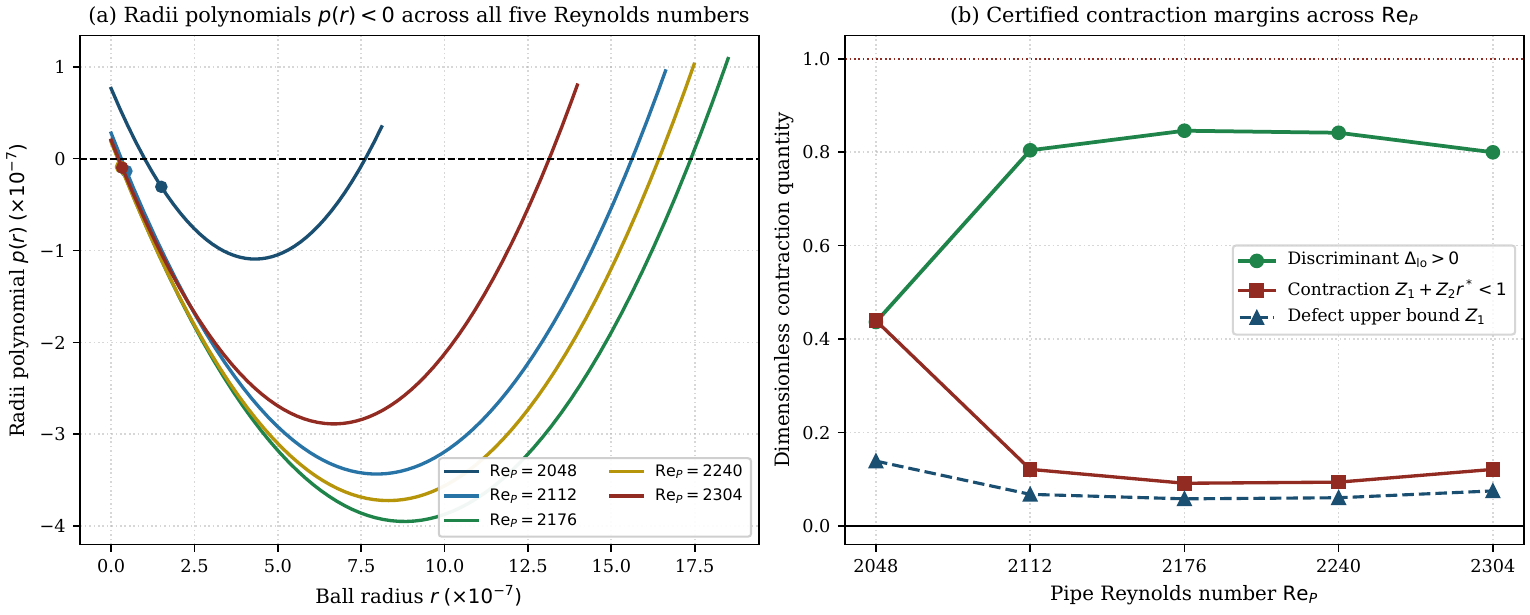}
  \caption{\textbf{(a)} Certified radii polynomials $p(r) = \frac{1}{2} Z_2 r^2 - (1 - Z_1)r + Y_0$ across all five isolated Reynolds numbers $\ReNum_P \in \{2048, 2112, \allowbreak 2176, \allowbreak 2240, 2304\}$, showing the strictly negative validation intervals $(r_-^{\mathrm{root}}, r_+^{\mathrm{root}})$ (where $p(r) < 0$ certifies existence and uniqueness; strict contraction $Z_1 + Z_2 r < 1$ holds strictly below $(1-Z_1)/Z_2 = \frac{1}{2}(r_-^{\mathrm{root}} + r_+^{\mathrm{root}})$) and certified enclosure radii $r^*$ (filled circles). \textbf{(b)} Certified discriminant lower bound $\Delta_{\mathrm{lo}} > 0$, contraction factor $Z_1 + Z_2 r^* < 1$, and augmented linearization defect upper bound $Z_1$ across the five points (connecting lines are visual guides only).}
  \label{fig:radii_branch}
\end{figure}

\begin{figure}[p]
  \centering
  \includegraphics[width=\textwidth]{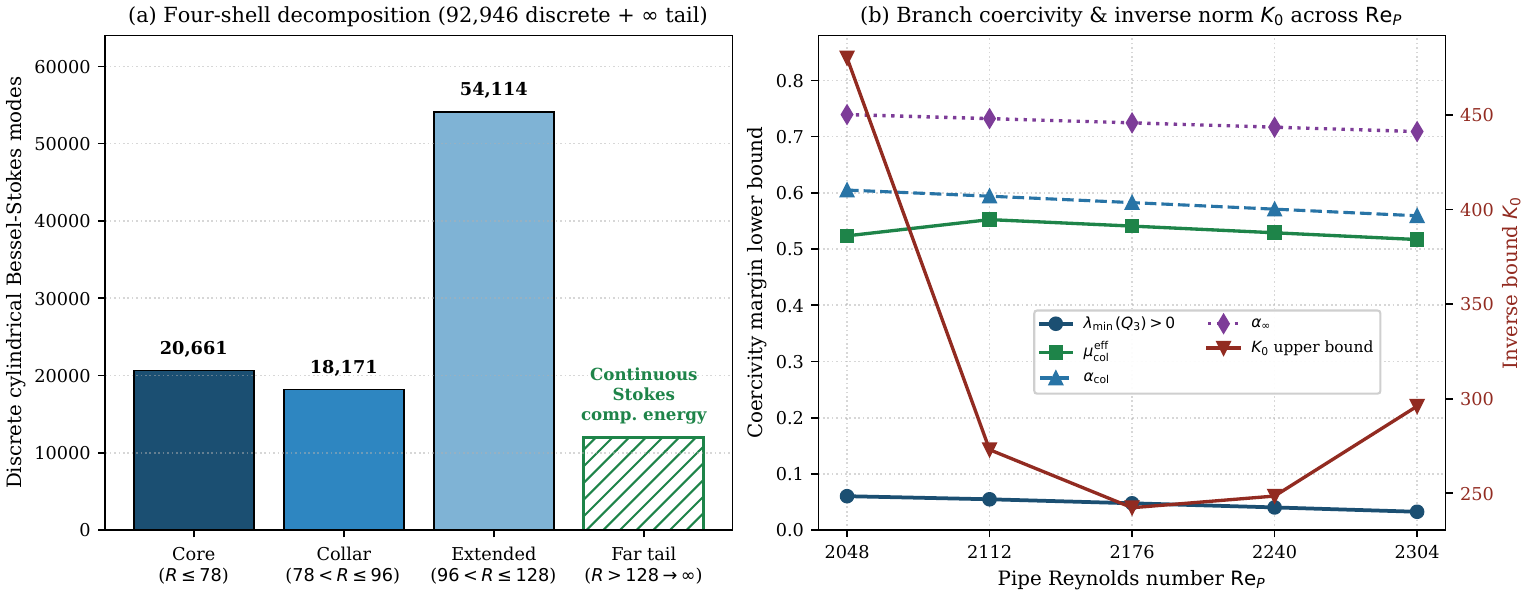}
  \caption{\textbf{(a)} Four-shell cylindrical Bessel--Stokes spectral decomposition ($R_c = 78$, $R_N = 96$, $R_{\mathrm{ext}} = 128$, $92{,}946$ discrete modes plus continuous cylindrical Stokes complementary-energy and weighted-Chebyshev-Gram far tail $R > 128 \to \infty$, depicted schematically with a finite hatched bar height). \textbf{(b)} Branch coercivity margins ($\lambda_{\min}(Q_3)$, $\mu_{\mathrm{col}}^{\mathrm{eff}}$, $\alpha_{\mathrm{col}}$, $\alpha_\infty$) and inverse norm upper bound $K_0$ across all five certified Reynolds numbers $\ReNum_P \in \{2048, 2112, 2176, 2240, 2304\}$.}
  \label{fig:shells_margins}
\end{figure}

Tables~\ref{tab:branch_summary}--\ref{tab:arb_verification} and Figures~\ref{fig:radii_branch}--\ref{fig:shells_margins} collect all quantitative bounds of Theorem~\ref{thm:main}. Across all five Reynolds numbers, the certified perturbation norm $\norm{u^*}_V$ exceeds $r^*$ by more than $4.18 \times 10^6$, and both the strictly non-axisymmetric ($m \ge 3$) and strictly axially varying ($k \ge 1$) projections exceed $r^*$ by more than $1.32 \times 10^6$, proving genuine three-dimensionality and non-laminar separation. Every inequality in Tables~\ref{tab:branch_summary}--\ref{tab:shell_coercivity} is rounded strictly outward from the archived binary64/Arb certificates using exact rational arithmetic and checked deterministically against the manuscript text.

\begin{table}[p]
\centering
\caption{Validated three-dimensional circular Hagen--Poiseuille pipe traveling waves in $\VG$ ($\mathcal{G} = \langle R_3, \mathcal{S}\rangle \cong D_3$, $\alpha = 39/16$, $\gamma_c = 1/2$, four-shell decomposition $R_c = 78$, $R_N = 96$, $R_{\mathrm{ext}} = 128$, $92{,}946$ discrete modes plus continuous far tail $R > 128$). Every bound is computed directly from the supplied polynomial seeds and mode catalog without cached intermediates (Section~\ref{sec:open_cpu_ver}) and rounded strictly outward. The bulk Reynolds number $\ReNum_m$ and normalized speed $c^*/U_{\mathrm{bulk}}$ are rounded point estimates from certified intervals; $Y_0$ is rounded outward from the full-precision product $K_0\|F\|_{V^*}$ (and may therefore lie slightly below the product of the separately rounded displayed factors); $\Delta$ is lower-bounded directly from full-precision $(Y_0, Z_1, Z_2)$; each displayed $r^*$ is rounded upward to five significant digits so $(Z_1, Z_2, r^*, Z_1 + Z_2 r^*)$ satisfy $p_{\mathrm{disp}}(r^*) < 0$ and $Z_1 + Z_2 r^* < 1$ jointly; $r_+$ is the downward-rounded four-decimal per-point interior uniqueness radius satisfying $p(r_+) < 0$; and $c^*$ enclosures are $7$-decimal outward-rounded.}
\label{tab:branch_summary}
\setlength{\tabcolsep}{2.2pt}
\scriptsize
\resizebox{\textwidth}{!}{%
\begin{tabular}{@{}rrrccccccccccc@{}}
\toprule
$\ReNum_P$ & $\ReNum_m$ & $c^*/U_{\mathrm{bulk}}$ & $\lambda_{\min}(Q_3)\ge$ & $K_0\le$ & $\|F\|_{V^*}\le$ & $Y_0\le$ & $Z_1\le$ & $Z_2\le$ & $\Delta\ge$ & $r^*$ & $Z_1+Z_2 r^*\le$ & $r_+$ & $c^*$ enclosure \\
\midrule
2048 & $1641.6$ & $1.323$ & $0.06050$ & $480.10$ & $1.592 \times 10^{-10}$ & $7.642 \times 10^{-8}$ & $0.13885$ & $1.997 \times 10^{6}$ & $0.4365$ & $1.5064 \times 10^{-7}$ & $0.4397$ & $7.2427 \times 10^{-7}$ & $[0.5301793,\,0.5301800]$ \\
2112 & $1711.3$ & $1.335$ & $0.05500$ & $273.03$ & $1.021 \times 10^{-10}$ & $2.787 \times 10^{-8}$ & $0.06762$ & $1.171 \times 10^{6}$ & $0.8040$ & $4.5701 \times 10^{-8}$ & $0.1212$ & $1.4842 \times 10^{-6}$ & $[0.5408550,\,0.5408553]$ \\
2176 & $1775.9$ & $1.342$ & $0.04786$ & $242.37$ & $7.978 \times 10^{-11}$ & $1.934 \times 10^{-8}$ & $0.05799$ & $1.071 \times 10^{6}$ & $0.8459$ & $3.1156 \times 10^{-8}$ & $0.0914$ & $1.6518 \times 10^{-6}$ & $[0.5478202,\,0.5478204]$ \\
2240 & $1838.5$ & $1.348$ & $0.04052$ & $248.54$ & $7.354 \times 10^{-11}$ & $1.828 \times 10^{-8}$ & $0.06036$ & $1.131 \times 10^{6}$ & $0.8416$ & $2.9526 \times 10^{-8}$ & $0.0938$ & $1.5609 \times 10^{-6}$ & $[0.5531288,\,0.5531290]$ \\
2304 & $1899.9$ & $1.352$ & $0.03278$ & $296.03$ & $6.813 \times 10^{-11}$ & $2.017 \times 10^{-8}$ & $0.07499$ & $1.385 \times 10^{6}$ & $0.7998$ & $3.3252 \times 10^{-8}$ & $0.1211$ & $1.2482 \times 10^{-6}$ & $[0.5574477,\,0.5574479]$ \\
\bottomrule
\end{tabular}%
}
\end{table}

\begin{table}[p]
\centering
\caption{Four-shell cylindrical Bessel--Stokes decomposition ($n_c = 20{,}661$, $n_{\mathrm{col}} = 18{,}171$, $n_{\mathrm{ext}} = 54{,}114$, verified rank-$K_{\mathrm{SVD}} = 512$ low-rank split, adaptive Region-B trial degree $N_{\mathrm{tr}}(m) =\allowbreak \max(48,\allowbreak \min(80,\allowbreak \lfloor(168-m)/2\rfloor))$), six-fold $D_3$ orbit-reduced strain coercivity ($134{,}250{,}496$ indexed cylindrical sample orbits covering $805{,}502{,}976$ full-cylinder points), Collar-Identity symmetrizer bounds, and unconditional $\delta_{\mathrm{Bessel},V}$ continuous far-tail bounds across all five certified Reynolds numbers $\ReNum_P \in \{2048, 2112, 2176, 2240, 2304\}$. All inequalities round strictly outward; $\tau$ is the exact stored symmetrizer weight and $r^*$ matches Table~\ref{tab:branch_summary}.}
\label{tab:shell_coercivity}
\footnotesize
\resizebox{\textwidth}{!}{%
\begin{tabular}{@{}lccccc@{}}
\toprule
Certified quantity & $\ReNum_P = 2048$ & $\ReNum_P = 2112$ & $\ReNum_P = 2176$ & $\ReNum_P = 2240$ & $\ReNum_P = 2304$ \\
\midrule
Cylindrical Sobolev constant $C_4^2 \le$ & $0.8447574$ & $0.8447574$ & $0.8447574$ & $0.8447574$ & $0.8447574$ \\
Strain grid bound $S_{\mathrm{grid}} \le$ & $1.160950$ & $1.158165$ & $1.156497$ & $1.155312$ & $1.154367$ \\
Strain coercivity $S_{\max}(U_0) \le$ & $1.173521$ & $1.169360$ & $1.166925$ & $1.165219$ & $1.163889$ \\
Collar coercivity floor $\alpha_{\mathrm{col}} \ge$ & $0.604968$ & $0.594068$ & $0.582638$ & $0.570991$ & $0.559237$ \\
Tail coercivity floor $\alpha_{\infty} \ge$ & $0.739217$ & $0.732021$ & $0.724476$ & $0.716787$ & $0.709027$ \\
Unconditional tail defect $\delta_{\mathrm{Bessel},V} \le$ & $2.467 \times 10^{-11}$ & $2.032 \times 10^{-11}$ & $1.908 \times 10^{-11}$ & $1.892 \times 10^{-11}$ & $1.937 \times 10^{-11}$ \\
All-to-$\infty$ residual $\|F(\bar{u},\bar{c})\|_{V^*} \le$ & $1.592 \times 10^{-10}$ & $1.021 \times 10^{-10}$ & $7.978 \times 10^{-11}$ & $7.354 \times 10^{-11}$ & $6.813 \times 10^{-11}$ \\
Core inverse defect $E_{cc} = \|I_c - A_c L_{cc}\|_F \le$ & $1.206 \times 10^{-8}$ & $8.645 \times 10^{-9}$ & $7.920 \times 10^{-9}$ & $7.752 \times 10^{-9}$ & $7.804 \times 10^{-9}$ \\
Core inverse norm $\|A_c\|_2 \le$ & $190.2393$ & $121.2356$ & $101.1269$ & $92.1799$ & $91.7603$ \\
Collar-core block norm $\|L_{\mathrm{col},c}\|_2 \le$ & $3.79942$ & $3.98419$ & $4.15423$ & $4.31779$ & $4.47766$ \\
Core-collar product norm $\|A_c L_{c,\mathrm{col}}\|_2 \le$ & $2.06650$ & $2.10592$ & $2.13721$ & $2.15702$ & $2.18882$ \\
Off-diagonal defect $\|R_{\mathrm{off}}\|_F \le$ & $1.511 \times 10^{-9}$ & $1.113 \times 10^{-9}$ & $1.124 \times 10^{-9}$ & $1.173 \times 10^{-9}$ & $1.234 \times 10^{-9}$ \\
Collar coupling norm $\|W_{c,\mathrm{col}}^T\|_2 \le$ & $19.2047$ & $7.3212$ & $5.0660$ & $4.3106$ & $4.3916$ \\
Symmetrizer weight $\tau$ & $0.11452$ & $0.10807$ & $0.10312$ & $0.09863$ & $0.09418$ \\
Symmetrizer norm $\|W\|_2 \le$ & $29.0499$ & $15.0166$ & $11.6019$ & $10.0711$ & $9.7045$ \\
Collar Schur coercivity $\mu_{\mathrm{col}}(\tau) \ge$ & $0.523519$ & $0.552406$ & $0.540861$ & $0.528992$ & $0.516959$ \\
Collar algebraic defect $\delta_{\mathrm{col}} \le$ & $1.037 \times 10^{-7}$ & $7.902 \times 10^{-8}$ & $7.645 \times 10^{-8}$ & $7.829 \times 10^{-8}$ & $8.271 \times 10^{-8}$ \\
Effective collar floor $\mu_{\mathrm{col}}^{\mathrm{eff}} \ge$ & $0.523519$ & $0.552406$ & $0.540861$ & $0.528992$ & $0.516959$ \\
Extended coupling $d_{1,\mathrm{ext}} \le$ & $0.153192$ & $0.157776$ & $0.162429$ & $0.167148$ & $0.172079$ \\
Wave-speed far-tail $c_{\mathrm{far,ub}} \le$ & $6.417 \times 10^{-2}$ & $6.026 \times 10^{-2}$ & $5.817 \times 10^{-2}$ & $5.680 \times 10^{-2}$ & $5.585 \times 10^{-2}$ \\
Total tail coupling $d_{1,\infty} \le$ & $0.258537$ & $0.265528$ & $0.272913$ & $0.280473$ & $0.288667$ \\
Core-tail coupling $d_{2,c,\infty} \le$ & $0.840464$ & $0.791930$ & $0.797403$ & $0.813768$ & $0.832823$ \\
Collar-tail coupling $d_{2,\mathrm{col},\infty} \le$ & $0.421828$ & $0.437681$ & $0.457026$ & $0.476910$ & $0.496934$ \\
Coercivity floor $\lambda_{\min}(Q_3) \ge$ & $0.060509$ & $0.055000$ & $0.047868$ & $0.040522$ & $0.032782$ \\
Linearization inverse bound $K_0 \le$ & $480.0901$ & $273.0281$ & $242.3681$ & $248.5318$ & $296.0221$ \\
Certified radius $r^*$ & $1.5064 \times 10^{-7}$ & $4.5701 \times 10^{-8}$ & $3.1156 \times 10^{-8}$ & $2.9526 \times 10^{-8}$ & $3.3252 \times 10^{-8}$ \\
\bottomrule
\end{tabular}%
}
\end{table}

\begin{table}[t]
\centering
\caption{Quantitative summary of verified computational components on the reference open-source Linux CPU stack (MIT verification code on BSD-3-Clause OpenBLAS and LGPL FLINT/Arb, executed under \texttt{python3 -OO} with zero \texttt{assert} statements; detailed provenance and fixtures are archived in the repository).}
\label{tab:arb_verification}
\setlength{\tabcolsep}{4pt}
\footnotesize
\begin{tabular}{@{} >{\raggedright\arraybackslash}p{0.27\textwidth} >{\raggedright\arraybackslash}p{0.44\textwidth} >{\raggedright\arraybackslash}p{0.24\textwidth} @{}}
\toprule
Verification component & Scope checked & Verified outcome \\
\midrule
Directed C99 \& BLAS/OMP env & Instruction audit on directed C99 libs (26{,}171 insns + FMA control), single-threaded OpenBLAS, \texttt{FE\_UPWARD}, FTZ/DAZ$=0$, $2^{-1074}\cdot 2^{1023}=2^{-51}$ & 0 unguarded FMA (control detected) \\
Arb-400 \& multi-thread checks & 2{,}384 Jeannerod--Rump DGEMM / $10^{-320}$ subnormal entries, diagonal DSYRK \& $|A||B|$ radius checks, Shift-Cholesky, Sylvester, 2D FFT, $65{,}536$-elem OpenMP rounding control & 0 clean, 0 subnormal violations; all controls detected \\
Basis, Wirtinger \& pre-cert & All $596$ $\bar{u}$ \& $579$ $u_0$ orbits ($r=1$ BC, $\divop u=0$ to $10^{-50}$), first-zero ordinal proof ($\nu=0\dots 126$), 47{,}139 Lommel amps ($\mathcal{B}\le 0.970$), $\delta_{\mathrm{Bessel},V}$ & 5/5 pts verified ($\mathcal{A}_{\mathrm{ext}} \le 0.800988$) \\
Stokes completeness ($R \le 96$) & $\ge 266$-bit Arb across 1{,}040 conservative-$m{-}1$ sectors (459{,}817 cells; $\gamma\cap\lambda$ IVT) & 38{,}832 real modes; 0 undecided, 0 missed, 0 dup. \\
Stokes completeness ($R \le 128$) & $\ge 266$-bit Arb across 1{,}821 conservative-$m{-}1$ sectors (948{,}578 cells; $\gamma\cap\lambda$ IVT) & 92{,}946 real modes; 0 undecided, 0 missed, 0 dup. \\
3D PDE residual ($Y_0$) & All $2{,}703$ test slots ($2{,}317$ support; $176$ Gauss nodes, outward-rounded 2D FFT, Arb comp.-energy + Poincar\'e) & 5/5 pts enclose $\|F\|_{V^*}$ \\
Six-fold $D_3$ strain \& Shift-Cholesky & $805{,}502{,}976$ full-cyl.\ $\to 268{,}500{,}992$ $R_3$-sector $\to 134{,}250{,}496$ indexed $D_3$ orbits/pt + $18{,}171\times 18{,}171$ Shift-Cholesky & 0 Sylvester fails (5/5 pts) \\
Dense Rump--BLAS, SVD \& far tail & All $5$ Jacobian blocks ($92{,}946\times 20{,}661$), verified rank-$512$ low-rank split, unconditional $\delta_{\mathrm{Bessel},V}$, $670$ Region-A exact Gram, $c_{\mathrm{far,ub}}$ & $Q_3 \succ 0$ on 5/5 pts \\
Standalone Arb-266 + exact-$\mathbb{Q}$ closure & SHA-256 digests, raw seed norms \& $20$ bulk intervals, $Q_3 \succ 0$, $\Delta>0$, $p(r^*), p(r_+)<0$, \texttt{N3} ($>0.0505$) \& $(\pm 3,0)$ ($>0.3415$) & 5/5 pts closed (\texttt{python3 -OO}) \\
Negative controls (\texttt{-OO}) & \texttt{FTZ=1} mode, weakened $\gamma_{n/2}$ DGEMM, perturbed $\bar{u}$, perturbed $\mu_{\mathrm{col}}$, altered raw norms, GL-176 degree guard \& GL duplicate-start check & 4/4 rejected by exact predicates \\
\bottomrule
\end{tabular}
\end{table}

\subsection{Scope boundaries and future directions}
Three natural extensions lie outside Theorem~\ref{thm:main} and remain open for future work: (1) validated pseudo-arclength continuation to connect the five certified isolated points, classify their branch topology, and determine whether and where a turning point occurs below $\ReNum_P = 2048$; (2) computer-assisted spectral stability (eigenvalue enclosure of the linearization) to certify the exact Morse index of the five certified waves; and (3) extending the pole-regular cylindrical Bessel--Stokes framework to other azimuthal symmetries (including \texttt{N2}, \texttt{N3}, \texttt{N4}, mirror-symmetric \texttt{M1}, and asymmetric \texttt{S1} waves \cite{PringleKerswell2007,PringleDuguetKerswell2009}) and to relative periodic orbits in pipe flow.

\subsection{Code and certificate availability}
The complete verification code (directed C99 kernels and Python verifiers), archived proof certificates, weighted-Jacobi polynomial centers, cylindrical Bessel--Stokes mode catalog, arithmetic and catalog completeness audits, standalone Arb-266 and exact rational closure checker, negative controls, table and figure generators, and reproduction script (\texttt{./reproduce.sh}) are archived under the MIT License (relying only on open-source BSD-3-Clause OpenBLAS and LGPL FLINT/Arb on Linux) at \url{https://github.com/krisselberg/pipe-3d-cap-cert} (release tag \texttt{v2.0.0}; discovery of the numerical approximations is separate from verification of the supplied inputs).

\section*{Disclosure on AI Use}
The solver implementations, verification and plotting scripts, and manuscript text were developed with generative AI coding and writing assistance. All reported numerical results, tables, and figures were produced by compiling and executing those solvers and verification scripts directly on the author's workstation or cloud compute instances, and all analytical checks, benchmark comparisons, and scientific interpretations were reviewed and verified by the author. The author assumes responsibility for all content.

\clearpage

{\small\raggedright
\bibliographystyle{plain}
\bibliography{references}
}

\end{document}